\documentclass[11pt,reqno]{amsart}
\usepackage[T1]{fontenc}
\usepackage{lmodern,amsmath,amssymb,amsthm,mathtools,mathrsfs}
\usepackage[margin=30mm]{geometry}
\usepackage{booktabs,enumitem}
\usepackage{iftex}
\iftexpadtex\else
  \usepackage{microtype}
\fi
\usepackage[colorlinks=true,linkcolor=blue,citecolor=blue,urlcolor=blue]{hyperref}
\usepackage{xurl}
\hypersetup{pdftitle={Asymptotic class numbers of even unimodular lattices},pdfauthor={Haowu Wang and Shaoyun Yi},pdfsubject={Class numbers, mass formulas, and automorphisms of positive definite lattices}}
\numberwithin{equation}{section}
\newtheorem{theorem}{Theorem}[section]
\newtheorem{proposition}[theorem]{Proposition}
\newtheorem{lemma}[theorem]{Lemma}
\theoremstyle{remark}
\newtheorem{remark}[theorem]{Remark}
\newcommand{\Z}{\mathbb Z}\newcommand{\Q}{\mathbb Q}
\newcommand{\R}{\mathbb R}\newcommand{\F}{\mathbb F}
\newcommand{\GL}{\operatorname{GL}}
\newcommand{\Ogroup}{\operatorname{O}}\newcommand{\Ugroup}{\operatorname{U}}
\newcommand{\rank}{\operatorname{rank}}\newcommand{\tr}{\operatorname{tr}}
\newcommand{\emb}{\operatorname{emb}}
\newcommand{\gen}{\operatorname{gen}}\newcommand{\ii}{\mathrm i}
\newcommand{\legendre}[2]{\genfrac{(}{)}{}{}{#1}{#2}}
\setlist[enumerate]{label=\textup{(\roman*)},leftmargin=*,itemsep=3pt}
\setlist[itemize]{leftmargin=*,itemsep=3pt}
\title[Asymptotic class numbers]{Asymptotic class numbers of even unimodular lattices}
\author{Haowu Wang}
\address{School of Mathematics and Statistics, Wuhan University, Wuhan 430072, Hubei, China}
\email{haowu.wangmath@whu.edu.cn}
\author{Shaoyun Yi}
\address{School of Mathematical Sciences, Xiamen University, Xiamen, Fujian 361005, China}
\email{yishaoyun926@xmu.edu.cn}
\date{\today}
\begin{document}
\begin{abstract}
For $n\ge1$ with $8\mid n$, let $h_n$ and $\mathfrak m_n$ denote the class number and mass of positive definite even unimodular lattices of rank $n$. In 1973, Kitaoka proposed $h_n\sim2\mathfrak m_n$. In 1988, Bannai showed that the classes whose only isometries are $\pm\mathrm{id}$ carry asymptotically all of the mass. We establish Kitaoka's asymptotic and further prove that $h_n-2\mathfrak m_n\sim\mathfrak m_n n/|B_{n/2}|$, where $B_{n/2}$ is the $(n/2)$th Bernoulli number. For $n\ge24$, we expand $h_n/\mathfrak m_n-2$ through seven terms indexed by the rank of a primitive root sublattice. We give asymptotics for these terms, and the positive remainder has logarithm $-4n\log n+O(n)$. The proof combines uniform mass estimates with a Weyl chamber argument and uses the Siegel--Weil formula to identify mass-weighted representation averages with Fourier coefficients of Siegel Eisenstein series.
\end{abstract}
\maketitle
\enlargethispage{3pt}
\section{Introduction and main results}
\label{sec:introduction}

Throughout, $n$ is a positive multiple of eight, and the limit
$n\to\infty$ is taken through such multiples. Let $\mathcal L_n$ denote
the set of isometry classes of positive definite even unimodular
lattices of rank $n$. Write $\Ogroup(L)$ for the isometry group of
$L$ and $I_n$ for the identity in rank $n$. The class number and mass are defined as follows
\[
 h_n=|\mathcal L_n|,\qquad
 \mathfrak m_n=\sum_{[L]\in\mathcal L_n}\frac1{|\Ogroup(L)|}.
\]
These lattices form a single genus \cite[\S1]{King}.
The Minkowski--Siegel mass formula determines $\mathfrak m_n$ explicitly,
and $\{\pm I_n\}\subseteq\Ogroup(L)$ gives $h_n\ge2\mathfrak m_n$.
We compare $h_n$ with $2\mathfrak m_n$ and expand the excess
$h_n-2\mathfrak m_n$ in contributions from root sublattices.

\subsection{The class-number problem}
In 1973, Kitaoka \cite[Remark~2]{Kitaoka1973} proposed that
\[
                         h_n\sim2\mathfrak m_n, \qquad \text{as $n\to\infty$}.
\]
He distinguished this assertion from the weaker expectation that
the number of classes with isometry group $\{\pm I_n\}$ should be
asymptotic to $2\mathfrak m_n$. Both questions concern increasing
rank and determinant one. The fixed-rank results of Kitaoka
\cite{KitaokaClass1973} instead let the determinant tend to infinity.

Bannai proved the weaker assertion with an explicit error bound in
her 1988 thesis \cite[Theorem~2]{BannaiThesis}
(see also her 1990 memoir \cite{Bannai}). More precisely, if
\[
 \mathfrak m_n^{\mathrm{exc}}
 =\sum_{\substack{[L]\in\mathcal L_n\\
                   \Ogroup(L)\ne\{\pm I_n\}}}\frac1{|\Ogroup(L)|},
\]
then, for $n\ge144$,
\begin{equation}\label{eq:bannai-estimate}
 \frac{\mathfrak m_n^{\mathrm{exc}}}{\mathfrak m_n}
 \le\frac{2(8\pi)^{n/2}}{\Gamma(n/2)}
 =\exp\{-\tfrac12n\log n+O(n)\}.
\end{equation}
It follows that the number of classes with group $\{\pm I_n\}$ is
$2(\mathfrak m_n-\mathfrak m_n^{\mathrm{exc}})\sim2\mathfrak m_n$.
The excess over $2\mathfrak m_n$ is given by
\begin{equation}\label{eq:class-excess-identity}
 h_n-2\mathfrak m_n
 =\sum_{[L]\in\mathcal L_n}
              \frac{|\Ogroup(L)|-2}{|\Ogroup(L)|}.
\end{equation}
As the group order grows, the summand on the right tends to one.
By Minkowski's theorem \cite[\S2, pp.~198--200]{Minkowski1887}
(see also \cite[Theorem~1(i)]{SerreBounds}), the order of every finite
subgroup of $\GL_n(\Q)$ divides an explicit integer $\mathcal B(n)$,
given by the prime product in \eqref{eq:growth-minkowski}. Since
$\Ogroup(L)$ embeds in $\GL_n(\Q)$, we have $|\Ogroup(L)|\le\mathcal B(n)$.
If $h_n^{\mathrm{exc}}$ denotes the number
of classes with $\Ogroup(L)\ne\{\pm I_n\}$, then Lemma~\ref{lem:minkowski-growth}
and Bannai's estimate~\eqref{eq:bannai-estimate} give
\[
 h_n^{\mathrm{exc}}\le\mathcal B(n)\mathfrak m_n^{\mathrm{exc}}
 \le\mathfrak m_n\exp\{\tfrac12n\log n+O(n)\}.
\]
This upper bound is insufficient to establish
$h_n^{\mathrm{exc}}=o(\mathfrak m_n)$; see also \cite[p.~2]{Hoffmann2013}.

Park, Visser, Yatsyna, and Yoon \cite[Theorem~6.5]{ParkVisserYatsynaYoon}
combine mass formulas with bounds on isometry-group orders to
estimate the logarithm of the number of isometry classes of rank-$n$
positive definite unimodular lattices over the ring of integers of a
fixed totally real field. Their upper and lower bounds differ by
$n\log n+O(n)$ for a fixed field. For the even unimodular genus over
$\Z$, we prove $h_n\sim2\mathfrak m_n$ and give an expansion of
$h_n-2\mathfrak m_n$ in terms of root sublattices.

\subsection{The main theorem}
For a positive definite even lattice $T$, define the ordinary and
primitive representation averages by
\begin{equation}\label{eq:representation-mean}
 \mu_n(T)=\frac1{\mathfrak m_n}
       \sum_{[L]\in\mathcal L_n}\frac{\emb(T,L)}{|\Ogroup(L)|},
 \qquad
 \mu_n^{\mathrm{pr}}(T)=\frac1{\mathfrak m_n}
       \sum_{[L]\in\mathcal L_n}\frac{\emb_{\mathrm{pr}}(T,L)}{|\Ogroup(L)|}.
\end{equation}
Here $\emb(T,L)$ counts isometric embeddings $T\hookrightarrow L$, and
$\emb_{\mathrm{pr}}(T,L)$ counts those whose image has torsion-free
quotient in $L$. For lattices, $\oplus$ denotes orthogonal direct sum,
and $A_1^a$ is the sum of $a$ copies of the rank-one root lattice $A_1$.
For a positive definite even lattice $L$, write
\begin{equation}\label{eq:root-lattice-notation}
 R_2(L)=\{x\in L:(x,x)=2\} \qquad \text{and} \qquad R(L)=\Z R_2(L)
\end{equation}
for its set of roots and its root lattice, respectively.
Let $\mathscr R_r$ be the set of isometry classes of positive
definite even lattices $T$ of rank $r$ with $R(T)=T$.
In sums over $\mathscr R_r$, we use one representative of each
isometry class. Let $W(T)$ be generated by the root reflections of
$T$, and denote the number of elliptic elements in $W(T)$ by
\[
 e(T)=\#\{w\in W(T): w\text{ has no nonzero fixed vector on }T\otimes\R\}.
\]
For $1\le r\le7$, set
\begin{equation}\label{eq:root-coefficients}
 a_r(n)=\sum_{T\in\mathscr R_r}
                    \frac{2e(T)}{|\Ogroup(T)|}\mu_n^{\mathrm{pr}}(T).
\end{equation}

\begin{theorem}\label{thm:main}
Let $n$ be a positive integer with $8\mid n$. Then
\[
 a_1(n)=\frac{n}{|B_{n/2}|},
\]
where $B_{n/2}$ is the $(n/2)$th Bernoulli number. For $n\ge24$,
\begin{equation}\label{eq:main-expansion}
 \frac{h_n}{\mathfrak m_n}=2+\sum_{r=1}^7a_r(n)+\rho_n,
 \qquad \rho_n>0.
\end{equation}
As $n\to\infty$,
\begin{equation}\label{eq:coefficient-equivalents}
 a_r(n)\sim\frac{2}{2^{r(r+1)/2}r!}
       \left(\frac{n}{2\pi}\right)^{r(r-1)/4}a_1(n)^r
       \qquad(1\le r\le7)
\end{equation}
and
\begin{equation}\label{eq:rho-log-order}
 \log\rho_n=-4n\log n+O(n).
\end{equation}
In particular,
\begin{equation}\label{eq:main-equivalents}
 h_n\sim2\mathfrak m_n,\qquad
 h_n-2\mathfrak m_n\sim\mathfrak m_n\frac{n}{|B_{n/2}|}.
\end{equation}
\end{theorem}

For $1\le r\le7$, the coefficient $a_r(n)$ is positive for $n\ge24$
by Lemma~\ref{lem:fixed-means}.
Appendix~\ref{app:explicit-coefficients} expresses $a_1(n),\ldots,a_4(n)$
in terms of ordinary representation averages and evaluates the first
three explicitly.
We truncate the expansion in \eqref{eq:main-expansion} at rank seven
because an involution can already have a rootless coinvariant lattice
of rank eight, as explained in Remark~\ref{rem:rank-seven-truncation}.

The count of signed Weyl elements attached to primitive root
sublattices of ranks at most seven gives the correction terms
in \eqref{eq:main-expansion}. As in King's work on root-system
masses \cite[\S7]{King}, the Siegel--Weil formula identifies
ordinary representation averages with Fourier coefficients of
Siegel Eisenstein series. At fixed degree and Fourier index, the
Siegel series tends to one as the weight grows. Together with the
archimedean factor, this estimate gives the asymptotics of the
correction terms and the scale of the rank-eight contribution to
the remainder. Uniform mass estimates and group-order bounds
depending on the largest prime divisor control the exceptional
classes.

\subsection{Outline of the proof}
\smallskip\noindent\textit{Step 1. The expansion \eqref{eq:main-expansion}.}
An elliptic element $w\in W(T)$ attached to a primitive root
sublattice $T\subseteq L$ extends by the identity on $T^\perp$.
For $n\ge24$ and $\rank T\le7$, the signed extension
$u=\varepsilon\widetilde w$ determines its sign $\varepsilon$ and
recovers $T$ as the coinvariant lattice of $\varepsilon u$. Each image of $T$ corresponds to
$|\Ogroup(T)|$ primitive embeddings. Thus, if $e_7(L)$ counts the
isometries left after removing these signed elements and $\pm I_n$,
the mass average in Section~\ref{sec:root-expansion} gives
\[
 \rho_n=\frac1{\mathfrak m_n}\sum_{[L]\in\mathcal L_n}
                  \frac{e_7(L)}{|\Ogroup(L)|}\ge0.
\]

\smallskip\noindent\textit{Step 2. The coefficient asymptotics
\eqref{eq:coefficient-equivalents}.}
In Section~\ref{sec:coefficient-asymptotics}, the Siegel--Weil
formula \eqref{eq:siegel-weil} identifies $\mu_n(T)$ with the Fourier
coefficient at the half Gram matrix $B$ of $T$ in the normalized Siegel Eisenstein
series of degree $r$ and weight $n/2$, for $n/2>r+1$. For fixed
$r$ as $n\to\infty$, the dependence on $B$ in Siegel's formula is
through
\[
 (\det B)^{(n-r-1)/2}b(B,n/2),
 \qquad b(B,n/2)=1+O_r(2^{-n/2}),
\]
where $b(B,n/2)$ is the Siegel series. A proper even overlattice has
determinant at most a quarter of $\det T$, so passing to primitive
representation averages changes the result by a relative error
$O_T(4^{-n/2})$. For $2\le r\le7$, the determinant
$2^r$ of $A_1^r$ exceeds the bound $3\cdot2^{r-2}$ for the other
rank-$r$ root lattices. This makes $A_1^r$ the leading contribution
to $a_r(n)$. The archimedean factors give
\eqref{eq:coefficient-equivalents}, and the degree-one coefficient
gives the exact formula for $a_1(n)$.

\smallskip\noindent\textit{Step 3. The lower bound for $\rho_n$.}
Section~\ref{sec:remainder-lower} counts the product of the eight
root reflections in each primitive copy of $A_1^8$ and its negative.
The moving ranks $8$ and $n-8$ exclude both isometries from the
signed count in Step~1 and allow the copy to be recovered. Hence
\[
 \rho_n\ge\frac{\mu_n^{\mathrm{pr}}(A_1^8)}{2^7\cdot8!}>0.
\]
The fixed-rank estimate from Step~2 gives logarithm
$-4n\log n+O(n)$ for this lower bound.

\smallskip\noindent\textit{Step 4. The upper bound for $\rho_n$.}
For the upper bound in Section~\ref{sec:remainder-upper}, the Weyl
chamber argument first shows that $e_7(L)=0$ outside the exceptional
set $\mathcal E_n$ when $\rank R(L)\le7$. The set $\mathcal E_n$
consists of classes admitting an odd-prime-order isometry of
coinvariant rank at least eight,
an involution with both eigenspaces of dimension at least eight,
or a primitive sublattice of rank at most seven and determinant
at most $128$ whose orthogonal complement admits an isometry
squaring to minus the identity. Outside $\mathcal E_n$, every prime divisor of
$|\Ogroup(L)|$ is at most seven. The resulting group-order bound
$e^{O(n)}$ converts the ordinary rank-eight representation averages
into a bound for the classes with $\rank R(L)\ge8$. Thus
\[
 \rho_n
 \le \frac{|\mathcal E_n|}{\mathfrak m_n}
      +e^{O(n)}\sum_{T\in\mathscr R_8}\mu_n(T)
 \le \frac{|\mathcal E_n|}{\mathfrak m_n}+e^{-4n\log n+O(n)}.
\]
It remains to bound $|\mathcal E_n|/\mathfrak m_n$ by
$e^{-4n\log n+O(n)}$. Section~\ref{sec:prime-estimates} partitions the classes by the
largest prime divisor $p$ of $|\Ogroup(L)|$. If $p\ge11$,
Cauchy's theorem gives an isometry of order $p$ with coinvariant
rank at least ten. The weighted mass estimate bounds the count
of these classes. For $p\le7$, the bound $e^{O(n)}$ on the group
orders converts the three exceptional mass estimates into a class
count. The uniform mass estimates use the quadratic and Hermitian
mass formulas and sums of inverse local densities, with the local
calculations in Appendix~\ref{app:mass-estimates}. This proves the
upper bound in \eqref{eq:rho-log-order}.

\section{Notation and preliminaries}
\label{sec:preliminaries}

\subsection*{Notations}
Write $I_V$ for the identity map on a vector space $V$.
All logarithms are natural.
Empty sums and products have values zero and one, respectively.
For a ring $A$, write $\operatorname{Mat}_r(A)$ for the $r\times r$
matrices over $A$, and $\operatorname{Sym}_r(A)$ for its symmetric
matrices. $\tr$ denotes matrix trace.
For a fundamental discriminant $D$, the Kronecker symbol defines the
primitive quadratic Dirichlet character $\chi_D(j)=\legendre{D}{j}$.
Write $L(s,\chi)$ for the Dirichlet $L$-function of $\chi$.
A superscript $(N)$ on an $L$-function omits the Euler factors at primes
dividing the integer $N$.
Constants in $O(\ )$ are absolute unless a dependence is specified
by a subscript. An inequality $F_n\le e^{-cn\log n+O(n)}$ means
that $F_n\le e^{-cn\log n+Cn}$ for some constant $C$ and all
sufficiently large $n$.

\subsection{Quadratic lattices}
An integral lattice is a free abelian group of finite rank with a
positive definite symmetric bilinear form taking values in $\Z$.
It is even if $(x,x)\in2\Z$ for every vector $x$, and unimodular
if its Gram determinant is one. We write $\operatorname{Gram}(L)$
for its Gram matrix in a chosen $\Z$-basis and
$\det L=\det\operatorname{Gram}(L)$, which is independent of that basis.
The dual of $L$ is
\[
 L'=\{x\in L\otimes_\Z\Q:(x,L)\subseteq\Z\}.
\]
For $c>0$, write $L(c)$ for $L$ with its bilinear form multiplied by $c$.
The discriminant group $D(L)=L'/L$ has order $\det L$. For even $L$,
its quadratic form is
\[
 q_L(x+L)=(x,x)/2+\Z.
\]
An isometry of lattices is a group isomorphism preserving their bilinear
forms. A sublattice $T\subset L$ is primitive if $L/T$ is torsion-free.

For $u\in\Ogroup(L)$, put $V=L\otimes\Q$ and define
\begin{equation}\label{e_invariant_coinvariant_lattice}
 \begin{aligned}
 V^u&=\ker(u-I_V),&
 V_u&=(V^u)^\perp=\operatorname{im}(u-I_V),\\
 L^u&=L\cap V^u,& L_u&=L\cap V_u.
 \end{aligned}
\end{equation}
The invariant lattice $L^u$ and the coinvariant lattice $L_u$ are
primitive, and $\rank L_u=\dim V_u=\rank(u-I_V)$.

Write $\gen(L)$ for the set of isometry classes of lattices isometric to
$L$ over $\R$ and every $\Z_p$. Its mass is
\[
 \mathfrak m_L=\sum_{[N]\in\gen(L)}\frac1{|\Ogroup(N)|}.
\]
For positive definite lattices this is a finite sum.
For $[L]\in\mathcal L_n$, we have
$\mathfrak m_L=\mathfrak m_n$.
The mass weights are essential for the local mass formula.
To recover the class number, one must also control the isometry-group
orders.

\subsection{Bernoulli numbers and the mass formula}\label{sec:bernoulli-mass}
Our Bernoulli convention is
\[
 \frac{t}{e^t-1}=\sum_{j\ge0}B_j\frac{t^j}{j!}.
\]
Write $\zeta(s)$ for the Riemann zeta function and $\Gamma(s)$
for Euler's gamma function. As $j\to\infty$, Euler's formula and Stirling's formula give
\begin{equation}\label{eq:bernoulli-growth}
 |B_{2j}|=\frac{2(2j)!}{(2\pi)^{2j}}\zeta(2j)
 =4\sqrt{\pi j}\left(\frac{j}{\pi e}\right)^{2j}
                      \bigl(1+O(j^{-1})\bigr).
\end{equation}
Since $n/2$ is even, \eqref{eq:bernoulli-growth} gives
\begin{equation}\label{eq:alpha-growth}
 \log\frac{n}{|B_{n/2}|}=-\frac n2\log n+O(n).
\end{equation}
The even unimodular mass formula is
\begin{equation}\label{eq:intro-mass}
 \mathfrak m_n=\frac{|B_{n/2}|}{n}
                         \prod_{j=1}^{n/2-1}\frac{|B_{2j}|}{4j};
\end{equation}
see \cite[\S2]{King} and \cite{ConwaySloaneMass}.
Combining \eqref{eq:intro-mass} with \eqref{eq:bernoulli-growth} gives
\begin{equation}\label{eq:mass-log-growth}
                         \log\mathfrak m_n=\frac14 n^2\log n+O(n^2).
\end{equation}

\subsection{Root lattices}
By the ADE classification, $R(L)$ is an orthogonal sum of root lattices
of types $A_j$ ($j\ge1$), $D_j$ ($j\ge4$), and $E_6,E_7,E_8$.
For a root $\rho$, the reflection
\[
 s_\rho(x)=x-(x,\rho)\rho
\]
lies in $\Ogroup(L)$.
These reflections generate the Weyl group $W(R(L))$, which fixes the
orthogonal complement of the root span pointwise.
For the zero lattice we take $\det(0)=1$ and $W(0)=\{1\}$.

For a sublattice $T\subset L$, its primitive closure is
$L\cap(T\otimes\Q)$, the primitive sublattice with the same rational
span as $T$. Even overlattices of $T$ correspond to $q_T$-isotropic
subgroups of $D(T)$.

\subsection{Masses of lattice--isometry pairs and gluings}
For a finite group $G$ acting on a finite set $X$ with stabilizers $G_x$,
orbit--stabilizer gives
\begin{equation}\label{eq:mass-orbit-stabilizer}
 \sum_{[x]\in G\backslash X}\frac1{|G_x|}=\frac{|X|}{|G|}.
\end{equation}
For pairs $(L,u)$ with $u\in\Ogroup(L)$ of a specified type
invariant under conjugation, the automorphism group of $(L,u)$ is the
centralizer $C_{\Ogroup(L)}(u)$. Applying \eqref{eq:mass-orbit-stabilizer}
to the conjugation action for each $L$, we obtain the mass of
these pairs as
\[
 \sum_{[(L,u)]}\frac{1}{|C_{\Ogroup(L)}(u)|}
 =
 \sum_{[L]}
 \frac{\#\{u\in\Ogroup(L):u\text{ has the specified type}\}}
      {|\Ogroup(L)|}.
\]
Each lattice class admitting such an isometry contributes at least
$1/|\Ogroup(L)|$ to the sum on the right, so the mass of the pairs
is an upper bound for the mass of those lattice classes.

Projection duality and the following gluing identity will be used
to estimate masses with prescribed isometries.

\begin{lemma}\label{lem:projection-gluing}
Let $L$ be unimodular and $S\subset L$ primitive, and put
$K=L\cap S^\perp$. Write $\operatorname{pr}_S$ for orthogonal
projection onto $S\otimes\Q$. Then
\begin{equation}\label{eq:projection-duality}
 \operatorname{pr}_S(L)=S',\qquad
 L/(S\oplus K)\simeq S'/S\simeq K'/K,\qquad
 \det S=\det K.
\end{equation}
For fixed even lattices $S,K$, let
$\mathcal I=\operatorname{Isom}^{-}(D(S),D(K))$ be the group isomorphisms
$\varphi:D(S)\to D(K)$ satisfying $q_K(\varphi(x))=-q_S(x)$.
The even unimodular overlattices of
$S\oplus K$ in which both factors are primitive correspond to
$\varphi\in\mathcal I$. Their mass, with $S$ and $K$ distinguished
and each preserved setwise, is
\[
 \frac{|\mathcal I|}{|\Ogroup(S)|\,|\Ogroup(K)|}.
\]
\end{lemma}
\begin{proof}
An integral linear form on $S$ extends to $L$, since $L/S$ is free.
Self-duality gives $\operatorname{pr}_S(L)=S'$, and the induced
map to $S'/S$ has kernel $S\oplus K$. Since $K$ is primitive and
$L\cap K^\perp=S$, interchanging $S$ and $K$ in the extension argument
gives $L/(S\oplus K)\simeq K'/K$.

The image of $L/(S\oplus K)$ in $D(S)\oplus D(K)$ projects
isomorphically onto both factors. The evenness of $L$ makes
this image the graph of an anti-isometry. Conversely, the inverse
image of such a graph in $S'\oplus K'$ is even and has determinant
one, and its intersections with the two rational summands are
$S$ and $K$. The action of $\Ogroup(S)\times\Ogroup(K)$ on
$\mathcal I$ gives the isometry classes with the two sublattices
distinguished. The stabilizer of $\varphi\in\mathcal I$ is the
isometry group of the corresponding overlattice preserving both
sublattices setwise, so \eqref{eq:mass-orbit-stabilizer} gives the
mass formula.
\end{proof}

Suppose $K$ is the underlying quadratic lattice of a Hermitian
lattice $T$. Write $\Ugroup(T)$ for the group of isometries of $T$
that are linear over its coefficient ring.
For gluings with $S$ and $K$ distinguished and the
Hermitian structure on $K$ preserved, the acting group on
$\mathcal I$ is $\Ogroup(S)\times\Ugroup(T)$. A pair
$(g_S,g_T)$ stabilizes the graph of $\varphi\in\mathcal I$ exactly
when $\overline g_T\circ\varphi=\varphi\circ\overline g_S$, where
the bars denote the induced maps on the discriminant groups.
Thus the stabilizer is the automorphism group of the gluing with
these data, and by \eqref{eq:mass-orbit-stabilizer} the mass of
these gluing classes is
\begin{equation}\label{eq:hermitian-gluing-mass}
 \frac{|\mathcal I|}{|\Ogroup(S)|\,|\Ugroup(T)|}.
\end{equation}

\subsection{Finite isometry groups}
The isometry group of a positive definite lattice of rank $n$ embeds
as a finite subgroup of $\GL_n(\Q)$.
For a prime $p$, set
\begin{equation}\label{eq:growth-minkowski}
 \nu_p(n)=\sum_{j\ge0}\left\lfloor\frac{n}{p^j(p-1)}\right\rfloor,
 \qquad \mathcal B_p(n)=p^{\nu_p(n)},\qquad
 \mathcal B(n)=\prod_{\substack{p\le n+1\\p\text{ prime}}}\mathcal B_p(n),
\end{equation}
where $\lfloor x\rfloor$ is the greatest integer not exceeding $x$.
We also put
\[\mathcal B_{\le p}(n)=\prod_{q\le p}\mathcal B_q(n),\]
where the product is over primes $q$.

\begin{lemma}\label{lem:minkowski-growth}
The order of every finite subgroup of $\GL_n(\Q)$ divides
$\mathcal B(n)$. For every fixed finite set $P$ of primes,
\begin{equation}\label{eq:minkowski-growth}
 \log\prod_{p\in P}\mathcal B_p(n)=O_P(n),\qquad
 \log\mathcal B(n)\le n\log n+O(n).
\end{equation}
\end{lemma}
\begin{proof}
The divisibility follows from Minkowski's theorem
\cite[Theorem~1(i)]{SerreBounds}.
For each prime $p$,
\[
 \nu_p(n)\le \frac{n}{p-1}\sum_{j\ge0}p^{-j}
            =\frac{np}{(p-1)^2}.
\]
Hence, for fixed $P$,
\[
 0\le\log\prod_{p\in P}\mathcal B_p(n)
 =\sum_{p\in P}\nu_p(n)\log p
 \le n\sum_{p\in P}\frac{p\log p}{(p-1)^2}=O_P(n).
\]
Since $p/(p-1)^2=p^{-1}+O(p^{-2})$ and $\sum_p(\log p)/p^2$
converges, Mertens's first theorem for the sum over primes gives
\[
 \log\mathcal B(n)
 \le n\sum_{p\le n+1}\frac{p\log p}{(p-1)^2}
 =n\sum_{p\le n+1}\frac{\log p}{p}+O(n)
 =n\log n+O(n). \qedhere
\]
\end{proof}

For an integer $m\ge2$, let $P^+(m)$ denote its largest prime divisor.
By Lemma~\ref{lem:minkowski-growth}, the prime divisors of
$|\Ogroup(L)|$ are at most $n+1$. Thus we have the partition
\begin{equation}\label{eq:largest-prime-partition}
 \mathcal L_n=\bigsqcup_{\substack{p\le n+1\\p\text{ prime}}}\mathcal L_{n,p},
 \qquad
 \mathcal L_{n,p}=\{[L]\in\mathcal L_n:P^+(|\Ogroup(L)|)=p\}.
\end{equation}
When $P^+(|\Ogroup(L)|)\le7$, Lemma~\ref{lem:minkowski-growth} gives
\begin{equation}\label{eq:small-prime-group-bound}
 |\Ogroup(L)|\le\mathcal B_2(n)\mathcal B_3(n)
                    \mathcal B_5(n)\mathcal B_7(n)=e^{O(n)}.
\end{equation}

\section{The expansion by root subspaces}\label{sec:root-expansion}

We prove the identity in \eqref{eq:main-expansion} by counting the
signed Weyl elements attached to primitive root sublattices.

\subsection{Small root lattices and Weyl chambers}
\begin{lemma}\label{lem:small-root-overlattices}
Every even overlattice of a root lattice of rank at most seven
is generated by its roots. Consequently, if the root lattice
of an even lattice has rank at most seven, it is primitive.
\end{lemma}
\begin{proof}
The rank-zero case is immediate. Let $T$ have rank $1\le r\le7$,
and choose a basis $b_1,\ldots,b_r$ consisting of roots. Let
$b_1^*,\ldots,b_r^*$ be its Gram--Schmidt orthogonalization.
Given $x\in T\otimes\R$, define $x_r,x_{r-1},\ldots,x_0$
recursively, starting with $x_r=x$. For $i=r,r-1,\ldots,1$,
choose an integer $m_i$ nearest to the $b_i^*$-coordinate of $x_i$
and set
\[
 c_i=\frac{(x_i,b_i^*)}{\|b_i^*\|^2},\qquad
 x_{i-1}=x_i-m_i b_i,\qquad |c_i-m_i|\le\frac12.
\]
Since $b_i-b_i^*$ lies in the span of $b_1^*,\ldots,b_{i-1}^*$,
this changes the $b_i^*$-coordinate to $c_i-m_i$ and leaves
the $b_j^*$-coordinates for $j>i$ unchanged. Thus $y=x_0$
represents $x+T$ and satisfies
\[
 \|y\|^2=\sum_{i=1}^r(c_i-m_i)^2\|b_i^*\|^2
 \le\frac14\sum_{i=1}^r\|b_i^*\|^2
 \le\frac14\sum_{i=1}^r\|b_i\|^2
 =\frac r2<4.
\]
If $T\subseteq N$ is an even overlattice and $x+T$ is a nonzero
coset of $N/T$, then $y\in N$ and $y\ne0$. Evenness gives
$(y,y)=2$, so these representatives and the roots of $T$
generate $N$.

To prove that $R(L)$ is primitive when its rank is at most seven,
put $T=R(L)$ and let
$N=L\cap(T\otimes\Q)$ be its primitive closure. Then $N$ is an
even overlattice of $T$ and is therefore generated by its roots.
Every root of $N$ is a root of $L$ and hence belongs to $T$.
Thus $N=T$, so $T$ is primitive in $L$.
\end{proof}

We recall two standard chamber facts.

\begin{lemma}\label{lem:chamber-facts}
Let $\Phi$ be a root system in a Euclidean space with irreducible
components of types $A$, $D$, or $E$ and roots of squared length two.
Fix a system $\Phi^+$ of positive roots.
\begin{enumerate}
\item If a finite orthogonal group $G$ preserves $\Phi$ and contains
$W(\Phi)$, then
\[
 G=W(\Phi)\rtimes H,\qquad H=\{g\in G:g\Phi^+=\Phi^+\}.
\]
The coinvariant subspace of every element of $H$ contains no root.
\item For $w\in W(\Phi)$, put $U=\operatorname{im}(w-1)$ and
$T=\Z(\Phi\cap U)$. Then $T$ spans $U$, and $w\in W(T)$
is elliptic on $U$.
\end{enumerate}
\end{lemma}
\begin{proof}
For (i), the semidirect product follows from the normality of
$W(\Phi)$ in $G$ and its simply transitive action on positive
systems \cite[\S4.2, (4.2)--(4.3)]{Chenevier2025}.
For $h\in H$, $\operatorname{im}(h-1)$ is orthogonal to the half-sum
of the positive roots, which $h$ fixes and which pairs nontrivially
with every root.

For (ii), Steinberg's theorem \cite[Theorem~1.5]{Steinberg1964}
(see \cite[Theorem~1.1]{Lehrer2004}) applied to $\ker(w-1)$
expresses $w$ as a product of reflections in roots in
$U=\ker(w-1)^\perp$. Thus $w\in W(T)$ and $w$ fixes
$(\operatorname{span}_{\R}T)^\perp$, giving
$U\subseteq\operatorname{span}_{\R}T\subseteq U$.
Since $U\cap\ker(w-1)=0$, $w$ is elliptic on $U$.
\end{proof}

\subsection{The signed Weyl count}
King \cite[\S6]{King} used the subgroup generated by the root
reflections and $-I_n$ to sharpen class-number lower bounds.

For a primitive root sublattice $T\subseteq L$, an elliptic element
$w\in W(T)$ extends to an isometry $\widetilde w$ of $L$ by the
identity on $T^\perp$. For $n\ge24$, set
\begin{equation}\label{eq:signed-weyl-set}
 S_7(L)=\{\pm I_n\}\cup
 \left\{\varepsilon\widetilde w:
 \begin{array}{l}
  T\subseteq L\text{ a primitive root sublattice},\\
      1\le\rank T\le7,\\
  w\in W(T)\text{ elliptic},\quad \varepsilon\in\{\pm1\}
 \end{array}\right\}.
\end{equation}

\begin{lemma}\label{lem:signed-weyl-count}
Let $n\ge24$ and $[L]\in\mathcal L_n$, and set
$e_7(L)=|\Ogroup(L)\setminus S_7(L)|$. Then
\begin{equation}\label{eq:pointwise-remainder}
 e_7(L)=|\Ogroup(L)|-2-
       \sum_{r=1}^7\sum_{T\in\mathscr R_r}
       \frac{2e(T)}{|\Ogroup(T)|}\emb_{\mathrm{pr}}(T,L)\ge0.
\end{equation}
If $\rank R(L)\le7$ and $\Ogroup(L)=\langle-I_n,W(R(L))\rangle$,
then $e_7(L)=0$.
\end{lemma}
\begin{proof}
Each root reflection of a sublattice $T$ extends to $L$, so the
extension $\widetilde w$ in \eqref{eq:signed-weyl-set} is an
isometry of $L$. For $u=\varepsilon\widetilde w$, ellipticity gives
$\rank(u-\varepsilon I_n)=\rank T\in\{1,\ldots,7\}$.
Since $(u+\varepsilon I_n)-(u-\varepsilon I_n)=2\varepsilon I_n$,
rank subadditivity gives
\[
 \rank(u+\varepsilon I_n)
 \ge n-\rank(u-\varepsilon I_n)
 \ge n-7>7.
\]
It follows that
\begin{equation}\label{eq:signed-weyl-sign}
 \{\eta\in\{\pm1\}:\rank(u-\eta I_n)\le7\}=\{\varepsilon\}.
\end{equation}
The coinvariant space of $\varepsilon u$ is $T\otimes\Q$, so
primitivity gives $T=L_{\varepsilon u}$, and $w=(\varepsilon u)|_T$.
Thus each primitive copy of $T$ contributes $2e(T)$ distinct signed
elements apart from $\pm I_n$. Every embedding with the same image
is obtained from a fixed embedding by precomposing with a unique
element of $\Ogroup(T)$. This proves \eqref{eq:pointwise-remainder}.

Suppose now that
\[
 \rank R(L)\le7,\qquad
 \Ogroup(L)=\langle-I_n,W(R(L))\rangle.
\]
Since $-I_n$ is central, every isometry has the form $\pm w$ with
$w\in W(R(L))$. For $w\ne I_n$, set
\[
 U=\operatorname{im}(w-I_n)\subseteq L\otimes\R,\qquad
 T=\Z(R_2(L)\cap U).
\]
By Lemma~\ref{lem:chamber-facts}(ii), $T$ spans $U$ and
$w\in W(T)$ is elliptic on $U$. Since $T\subseteq R(L)$, we have
\[
 1\le\rank T=\dim U\le\rank R(L)\le7.
\]
The primitive closure $L\cap U$ is an even overlattice of $T$.
By Lemma~\ref{lem:small-root-overlattices}, it is generated by its
roots, so
\[
 L\cap U=\Z(R_2(L)\cap U)=T.
\]
Thus $T$ is primitive in $L$ and both $w$ and $-w$ belong to
$S_7(L)$. Since $\pm I_n\in S_7(L)$, we conclude that
$S_7(L)=\Ogroup(L)$.
\end{proof}

For $n\ge24$, taking the
normalized mass average of \eqref{eq:pointwise-remainder} gives
\begin{equation}\label{eq:rho-identity}
 \rho_n=\frac1{\mathfrak m_n}\sum_{[L]\in\mathcal L_n}
          \frac{e_7(L)}{|\Ogroup(L)|}
       =\frac{h_n}{\mathfrak m_n}-2-\sum_{r=1}^7a_r(n)\ge0.
\end{equation}
The strict positivity of $\rho_n$ follows from the lower bound in
Section~\ref{sec:remainder-lower}.

\section{The coefficient asymptotics}\label{sec:coefficient-asymptotics}

We use representation averages to prove \eqref{eq:coefficient-equivalents}
and the exact formula for $a_1(n)$ in Theorem~\ref{thm:main}.

Let $T$ be a positive definite even lattice of rank $r$ with a basis
$t_1,\ldots,t_r$, and put $B=((t_i,t_j))/2$. For a symmetric complex
matrix $Z$ with positive definite imaginary part, the degree-$r$
theta series of $L$ is
\begin{equation}\label{eq:siegel-theta-series}
 \Theta_L^{(r)}(Z)=\sum_{(x_1,\ldots,x_r)\in L^r}
                     e^{\pi\ii\tr(((x_i,x_j))Z)}.
\end{equation}
In \eqref{eq:siegel-theta-series}, the coefficient of
$e^{2\pi\ii\tr(BZ)}$ is $\emb(T,L)$, since the contributing
tuples are precisely the images of $t_1,\ldots,t_r$ under
isometric embeddings $T\hookrightarrow L$.

Put $k=n/2$ and let $E_k^{(r)}$ be the degree-$r$, weight-$k$
Siegel Eisenstein series for $\operatorname{Sp}_{2r}(\Z)$,
normalized to have constant term one. For $k>r+1$, the
Siegel--Weil formula for the even unimodular genus, due in this
case to Witt \cite[\S1, (10)]{Siegel1964}, gives
\begin{equation}\label{eq:siegel-weil}
 \frac{1}{\mathfrak m_n}\sum_{[L]\in\mathcal L_n}
 \frac{\Theta_L^{(r)}(Z)}{|\Ogroup(L)|}
 =E_k^{(r)}(Z).
\end{equation}
By \eqref{eq:siegel-weil}, the Fourier coefficient of $E_k^{(r)}$
at $B$ equals the representation average $\mu_n(T)$ defined in
\eqref{eq:representation-mean}.

\begin{lemma}\label{lem:fixed-means}
For each fixed positive definite even lattice $T$ of rank $r\ge1$,
as $n\to\infty$ through multiples of eight,
\begin{equation}\label{eq:fixed-mean-order}
 \log\mu_n(T)=-\tfrac r2n\log n+O_T(n).
\end{equation}
Moreover, $\mu_n^{\mathrm{pr}}(T)=\mu_n(T)(1+O_T(4^{-k}))$.
For each fixed $2\le r\le7$,
\begin{equation}\label{eq:coefficient-gamma-approximation}
 a_r(n)=\frac{2}{2^{r(r+1)/2}r!}\,
 \frac{\Gamma(k)^r}{\pi^{r(r-1)/4}\prod_{j=0}^{r-1}\Gamma(k-j/2)}\,
 a_1(n)^r\left(1+O_r\bigl((3/4)^k\bigr)\right).
\end{equation}
For every positive multiple $n$ of eight, $a_1(n)=n/|B_{n/2}|$.
As $n\to\infty$,
\[
 a_r(n)\sim\frac{2}{2^{r(r+1)/2}r!}
       \left(\frac{n}{2\pi}\right)^{r(r-1)/4}a_1(n)^r
       \qquad(1\le r\le7).
\]
For $n\ge24$, we have $\mu_n^{\mathrm{pr}}(A_1^r)>0$ for
$1\le r\le8$, and hence $a_r(n)>0$ for $1\le r\le7$.
\end{lemma}
\begin{proof}
For sufficiently large $k$, Siegel's Fourier coefficient formula
\cite[\S7, Theorem~18]{King} gives
\begin{equation}\label{eq:arch-mean}
 \mu_n(T)=
 \frac{2^{r(k-(r-1)/2)}\pi^{rk-r(r-1)/4}
                    (\det B)^{k-(r+1)/2}}
      {\prod_{j=0}^{r-1}\Gamma(k-j/2)}\,b(B,k).
\end{equation}
Here $b(B,k)$ is the Siegel series
\[
 b(B,k)=\sum_{R\in\operatorname{Sym}_r(\Q)/\operatorname{Sym}_r(\Z)}
           e^{2\pi\ii\tr(BR)}\mu(R)^{-k},\qquad
 \mu(R)=|(R\Z^r+\Z^r)/\Z^r|.
\]
Let $q(R)$ be the least positive integer for which $q(R)R$ is
integral. This is the exponent of the group defining $\mu(R)$,
so
\[q(R)\le\mu(R).\]
For $q(R)=q$ there are at most $q^{r(r+1)/2}$
symmetric residue classes, and $q=1$ contributes only $R=0$.
It follows that, for $k>r(r+1)/2+1$,
\begin{equation}\label{eq:Siegel-series-bound}
 |b(B,k)-1|\le\sum_{q\ge2}q^{r(r+1)/2-k}
            =\zeta(k-r(r+1)/2)-1=O_r(2^{-k}).
\end{equation}
Taking logarithms in \eqref{eq:arch-mean} and applying Stirling's
formula gives
\[
 \log\mu_n(T)
 =-\sum_{j=0}^{r-1}\log\Gamma(k-j/2)+O_T(k)
 =-rk\log k+O_T(k).
\]
Since $k=n/2$, this proves \eqref{eq:fixed-mean-order}.

Every isometric embedding $f:T\hookrightarrow L$ extends uniquely
to a primitive embedding of an even overlattice of $T$
(see \cite[\S1.7, pp.~134--135]{Kitaoka1986}). Pulling back the
primitive closure of $f(T)$ along the rational extension of $f$
gives this overlattice, and restriction to $T$ recovers $f$.
Averaging over $[L]\in\mathcal L_n$ gives
\begin{equation}\label{eq:overlattice-means}
 \mu_n(T)=\sum_{\substack{T\subseteq S\subseteq T'\\S\text{ even}}}
                                  \mu_n^{\mathrm{pr}}(S).
\end{equation}
The sum is finite since $T'/T$ is finite. For $S\supsetneq T$,
we have $\det S=[S:T]^{-2}\det T$. By \eqref{eq:arch-mean}
and \eqref{eq:Siegel-series-bound},
\[
 \frac{\mu_n(S)}{\mu_n(T)}
 \ll_r [S:T]^{-2k+r+1}\ll_r 4^{-k}.
\]
Since $\mu_n^{\mathrm{pr}}(S)\le\mu_n(S)$, subtracting the
terms with $S\supsetneq T$ in \eqref{eq:overlattice-means} gives
\[
 \mu_n^{\mathrm{pr}}(T)=\mu_n(T)\bigl(1+O_T(4^{-k})\bigr).
\]

For $r=1$, we have $\mathscr R_1=\{[A_1]\}$, $e(A_1)=1$,
and $|\Ogroup(A_1)|=2$. Every root of an even lattice is primitive.
As $k=n/2\ge4$, the average
$\mu_n(A_1)$ is the Fourier coefficient at $B=(1)$ in the
normalized elliptic Eisenstein series $E_k^{(1)}$. Since $4\mid k$ and $B_k<0$,
\[
 a_1(n)=\mu_n^{\mathrm{pr}}(A_1)=\mu_n(A_1)
       =-\frac{2k}{B_k}=\frac{n}{|B_{n/2}|}.
\]

Let $2\le r\le7$. For $T\in\mathscr R_r$ with $T\not\simeq A_1^r$,
order a simple-root basis $b_1,\ldots,b_r$ of $T$ so that $b_1$
and $b_2$ are adjacent, and let $b_i^*$ be the Gram--Schmidt vectors
for this order. Then
\[
 \det T=3\prod_{i=3}^r\|b_i^*\|^2\le3\cdot2^{r-2}.
\]
By \eqref{eq:arch-mean} and \eqref{eq:Siegel-series-bound},
\[
 \frac{\mu_n(T)}{\mu_n(A_1^r)}
 \ll_r\left(\frac{\det T}{2^r}\right)^{k-(r+1)/2}
 \ll_r(3/4)^k .
\]
Using the estimate for $\mu_n^{\mathrm{pr}}(A_1^r)$, the finiteness of
$\mathscr R_r$, and $e(A_1^r)=1$, $|\Ogroup(A_1^r)|=2^rr!$, we obtain
\[
 a_r(n)=\frac{1}{2^{r-1}r!}\mu_n(A_1^r)
             \left(1+O_r\bigl((3/4)^k\bigr)\right).
\]
Since $a_1(n)=(2\pi)^k/(\Gamma(k)\zeta(k))$ and the half Gram
matrix of $A_1^r$ has determinant one, \eqref{eq:arch-mean}
gives \eqref{eq:coefficient-gamma-approximation} upon using
$\zeta(k)=1+O(2^{-k})$ and \eqref{eq:Siegel-series-bound}. Now
\[
 \frac{\Gamma(k)^r}{\prod_{j=0}^{r-1}\Gamma(k-j/2)}
 \sim k^{r(r-1)/4}.
\]
Substituting this ratio and $k=n/2$ into
\eqref{eq:coefficient-gamma-approximation} gives the asymptotic
formula for $2\le r\le7$. For $r=1$, the formula is an identity.

For $1\le a\le3$, let $v_1,\ldots,v_a$ be the standard roots of
$A_1^a$. For $\varepsilon_i\in\{0,1\}$,
\[
 q_{A_1^a}\left(\frac12\sum_{i=1}^a\varepsilon_i v_i+A_1^a\right)
 =\frac14\sum_{i=1}^a\varepsilon_i+\Z .
\]
Every nonzero class has nonzero value, so $A_1^a$ has no proper
even overlattice. The roots $e_1-e_2$, $e_1+e_2$, and $e_3-e_4$
in the standard $D_8\subset E_8$ are mutually orthogonal.
The copies of $A_1^2$ and $A_1^3$ obtained from them are therefore
primitive in $E_8$. For $n\ge24$, we obtain primitive embeddings
\[
 A_1^r\hookrightarrow A_1^8=A_1^3\oplus A_1^3\oplus A_1^2
 \hookrightarrow E_8^3\hookrightarrow E_8^{n/8}
 \qquad (1\le r\le8),
\]
where the first embedding is as a direct summand. Thus
\[
 \mu_n^{\mathrm{pr}}(A_1^r)
 \ge\frac1{\mathfrak m_n|\Ogroup(E_8^{n/8})|}>0
 \qquad (1\le r\le8).
\]
For $1\le r\le7$, \eqref{eq:root-coefficients} then gives
$a_r(n)\ge\frac{1}{2^{r-1}r!}\mu_n^{\mathrm{pr}}(A_1^r)>0$.
\end{proof}

\section{Bounds for the remainder}\label{sec:remainder-bounds}

\subsection{The lower bound}\label{sec:remainder-lower}

Assume $n\ge24$.
For a primitive copy $T\simeq A_1^8$ in $L$, let $w$ be the product
of its eight commuting root reflections. Then
\[
 \rank(w-I_n)=8,\qquad \rank(w+I_n)=n-8>8.
\]
Thus both signed elements lie outside $S_7(L)$. For
$u=\varepsilon w$, the unique sign $\eta\in\{\pm1\}$ satisfying
$\rank(u-\eta I_n)=8$ is $\varepsilon$, and primitivity gives
$T=L_{\varepsilon u}$.
Each primitive copy is the image of $2^8\cdot8!$ embeddings, so
counting both signs and taking the normalized mass average yields
\begin{equation}\label{eq:rank-eight-lower}
 e_7(L)\ge\frac{\emb_{\mathrm{pr}}(A_1^8,L)}{2^7\cdot8!},
 \qquad
 \rho_n\ge\frac{\mu_n^{\mathrm{pr}}(A_1^8)}{2^7\cdot8!}>0,
\end{equation}
where positivity follows from Lemma~\ref{lem:fixed-means}.
Applying \eqref{eq:fixed-mean-order} and the estimate for
$\mu_n^{\mathrm{pr}}(T)$ in Lemma~\ref{lem:fixed-means} to $T=A_1^8$ gives
\[
 \log\mu_n^{\mathrm{pr}}(A_1^8)
 =\log\mu_n(A_1^8)+O(4^{-n/2})
 =-4n\log n+O(n).
\]
This proves the lower bound in \eqref{eq:rho-log-order} and the strict
positivity in \eqref{eq:main-expansion}.

\subsection{The upper bound}\label{sec:remainder-upper}
Assume $n\ge24$. We bound $\rho_n$ using the number of exceptional
classes and the representation averages of rank-eight root lattices.

\subsubsection{Reduction to exceptional classes}\label{sec:remainder-reduction}
We first isolate the classes for which the signed
Weyl count need not exhaust the isometry group.

Let $\mathcal E_n\subset\mathcal L_n$ consist of the classes
satisfying at least one of the following conditions.
\begin{enumerate}
\item An element of odd prime order has coinvariant rank at least eight.
\item An involution has both eigenspaces of dimension at least eight.
\item There is a primitive sublattice $S\subseteq L$ of rank at most seven
and determinant at most $128$ such that $K=S^\perp\cap L$ admits an
isometry $J$ satisfying $J^2=-I_K$, where $I_K$ is the identity on $K$.
\end{enumerate}

Let $u\in\Ogroup(L)$ have prime order $p$, and let $L_u$ be its
coinvariant lattice as in \eqref{e_invariant_coinvariant_lattice}.
The characteristic polynomial of $u$ on $L_u\otimes\Q$ is a power
of the $p$th cyclotomic polynomial $\Phi_p$, so
\[\rank L_u=r(p-1)\]
for some integer $r\ge1$.

\begin{lemma}\label{lem:small-moving-spaces}
Let $L$ be positive definite, even, and unimodular, and let
$u\in\Ogroup(L)$ have prime order. If its coinvariant rank is
at most seven, its coinvariant lattice contains a root. If moreover
$u$ is an involution, then $u\in W(R(L))$.
\end{lemma}
\begin{proof}
Put $d=\rank L_u$ and $p=\operatorname{ord}(u)$. The characteristic
polynomial of $u$ on $V_u$ is $\Phi_p^{d/(p-1)}$, so
\[
 \det(1-u\mid V_u)=p^{d/(p-1)}.
\]
By \eqref{eq:projection-duality}, $\operatorname{pr}_{L_u}(L)=L_u'$.
Since $1-u$ vanishes on $V^u$, we have
\[
 (1-u)L_u'=(1-u)L\subseteq L_u,\qquad
 [L_u:(1-u)L_u']=\frac{p^{d/(p-1)}}{\det L_u}.
\]
In particular, $\det L_u\le p^{d/(p-1)}\le2^d$. Blichfeldt's
bound for the Hermite constant \cite[\S1, p.~605]{Blichfeldt1929}
then gives
\[
 \min_{0\ne x\in L_u}(x,x)
 \le \frac2\pi\Gamma(2+d/2)^{2/d}(\det L_u)^{1/d}
 \le \frac4\pi\Gamma(2+d/2)^{2/d}.
\]
By log-convexity of $\Gamma$ and $\Gamma(2)=1$, we have
\[
 \Gamma(2+d/2)^{2/d}\le\Gamma(11/2)^{2/7}<\pi
 \qquad(1\le d\le7).
\]
The minimum is therefore less than four, so the even lattice $L_u$
contains a root $v$.

To prove $u\in W(R(L))$ for an involution $u$, note that $V_u$ is
its $(-1)$-eigenspace. The reflection $s_v$ sends $v$
to $-v$ and fixes $v^\perp$ pointwise. Thus $us_v$ acts as the
identity on $V^u\oplus\Q v$ and as $-1$ on $V_u\cap v^\perp$.
It is the identity if $d=1$, and otherwise an involution of
coinvariant rank $d-1$. Induction on $d$, starting with the identity,
gives $us_v\in W(R(L))$, hence $u=(us_v)s_v\in W(R(L))$.
\end{proof}

\begin{lemma}\label{lem:small-root-group-simplified}
Let $n\ge24$ and $[L]\in\mathcal L_n\setminus\mathcal E_n$.
If $R=R(L)$ has rank at most seven, then
\begin{equation}\label{e_O_L_n24}
 \Ogroup(L)=\langle-I_n,W(R)\rangle.
\end{equation}
\end{lemma}
\begin{proof}
Fix a system of positive roots of $L$ and let $H$ be its stabilizer
in $\Ogroup(L)$. By Lemma~\ref{lem:chamber-facts}(i), we have
\[
 \Ogroup(L)=W(R)\rtimes H.
\]
Put $K=R^\perp\cap L$. The longest Weyl element $w_0$ sends positive
roots to negative roots, so $\delta=-I_nw_0$ belongs to $H$ and
satisfies $\delta^2=I_n$. Since the Weyl group fixes $K$ pointwise,
we have $\delta|_K=-I_K$, and $K\ne0$ because $\rank R\le7<n$.

Since $[L]\notin\mathcal E_n$, every isometry of odd prime order has
coinvariant rank at most seven. By Lemma~\ref{lem:small-moving-spaces},
its coinvariant lattice contains a root. The coinvariant space of any
element of $H$ contains no root by Lemma~\ref{lem:chamber-facts}(i).
Cauchy's theorem therefore implies that $H$ is a $2$-group.

Since $[L]\notin\mathcal E_n$, every involution $u\in\Ogroup(L)$
has an eigenspace of dimension at most seven. One of $u$ and $-u$
is thus the identity or an involution of coinvariant rank at most
seven, so it belongs to $W(R)$ by Lemma~\ref{lem:small-moving-spaces}.
As
\[
 H\cap W(R)=\{I_n\},\qquad H\cap(-W(R))=\{\delta\},
\]
$\delta$ is the unique involution in $H$.
If $H\ne\langle\delta\rangle$, a power $v$ of an element outside
$\langle\delta\rangle$ has order four and satisfies $v^2=\delta$.
Its restriction $J=v|_K$ satisfies $J^2=-I_K$.
By Lemma~\ref{lem:small-root-overlattices}, $R$ is primitive.
Projection duality and Hadamard's inequality for a root basis give
\[
 \det K=\det R\le2^{\rank R}\le128.
\]
Taking $S=R$ in the third condition defining $\mathcal E_n$
gives $[L]\in\mathcal E_n$,
a contradiction. Thus $H=\langle\delta\rangle$, which gives
\eqref{e_O_L_n24}.
\end{proof}

By Lemmas~\ref{lem:small-root-group-simplified}
and~\ref{lem:signed-weyl-count},
\[
 e_7(L)=0
 \qquad([L]\in\mathcal L_n\setminus\mathcal E_n,\ \rank R(L)\le7).
\]
If $\rank R(L)\ge8$, any eight simple roots of $R(L)$ generate a
rank-eight root sublattice. In particular,
\[
 \sum_{T\in\mathscr R_8}\emb(T,L)\ge1
 \qquad(\rank R(L)\ge8).
\]
For $[L]\notin\mathcal E_n$, every isometry $u$ of odd prime order
$p$ satisfies $p-1\le\rank L_u\le7$. By Cauchy's theorem, every
prime divisor of $|\Ogroup(L)|$ is therefore at most seven.
Using \eqref{eq:small-prime-group-bound}, the rank-eight embedding
count, and $e_7(L)\le|\Ogroup(L)|$, we obtain
\begin{equation}\label{eq:rho-upper-reduction}
 \rho_n
 \le\frac{|\mathcal E_n|}{\mathfrak m_n}
  +\frac1{\mathfrak m_n}
    \sum_{\substack{[L]\in\mathcal L_n\setminus\mathcal E_n\\
                   \rank R(L)\ge8}}1
 \le\frac{|\mathcal E_n|}{\mathfrak m_n}
       +e^{O(n)}\sum_{T\in\mathscr R_8}\mu_n(T)
 \le\frac{|\mathcal E_n|}{\mathfrak m_n}+e^{-4n\log n+O(n)}.
\end{equation}
The last inequality uses the fixed-rank estimate
\eqref{eq:fixed-mean-order} and the finiteness of $\mathscr R_8$.
It remains to prove $|\mathcal E_n|/\mathfrak m_n\le e^{-4n\log n+O(n)}$.

\subsubsection{Counting the exceptional classes}\label{sec:prime-estimates}
We count by the largest prime divisor of $|\Ogroup(L)|$.
For primes at least eleven, the weighted odd-prime mass bound
controls the entire corresponding part of $\mathcal L_n$.
For primes at most seven, \eqref{eq:small-prime-group-bound}
converts the mass of the exceptional classes into a class count.

For an odd prime $p$ and integers $a,b$, define
\begin{equation}\label{eq:prime-involution-masses}
 q_n(p;b)
 =\sum_{\substack{[L]\in\mathcal L_n\\
          \exists\,u\in\Ogroup(L):\ \operatorname{ord}(u)=p,\ \rank L_u\ge b}}
          \frac{1}{|\Ogroup(L)|},\qquad
 b_n(a)
 =\sum_{\substack{[L]\in\mathcal L_n\\
          \exists\,u\in\Ogroup(L):\ \operatorname{ord}(u)=2,\\
          \min\{\rank L^u,\rank L_u\}\ge a}}
          \frac{1}{|\Ogroup(L)|}.
\end{equation}
Let $g_n$ be the mass of classes admitting a primitive sublattice $S$ with
\[
 \rank S\le7,\quad \det S\le128,\quad
 K=S^\perp\cap L\text{ admitting }J\in\Ogroup(K),\ J^2=-I_K.
\]
We allow $S=0$.

Appendix~\ref{app:mass-estimates} gives estimates for these masses
from the quadratic and Hermitian mass formulas. We use them in
the following form.

\begin{proposition}\label{prop:mass-input}
For fixed integers $a,b\ge2$, as $n\to\infty$,
\begin{align}
 \frac1{\mathfrak m_n}\sum_{\substack{3\le p\le n+1\\p\text{ prime}}}
       \mathcal B_{\le p}(n)q_n(p;b)
   &\le e^{-bn\log n/2+O_b(n)},\label{eq:input-odd}\\
 \frac{b_n(a)}{\mathfrak m_n}
   &\le e^{-an\log n/2+O_a(n)},\label{eq:input-involution}\\
 \frac{g_n}{\mathfrak m_n}
   &\le e^{-n^2\log n/8+O(n^2)}.\label{eq:input-gaussian}
\end{align}
\end{proposition}
\begin{proof}
To prove \eqref{eq:input-odd}, write $d=r(p-1)$ and let
$Y(n,r,p)$ be the factor defined in \eqref{eq:prime-Y}. By
\eqref{eq:prime-weighted-direct},
\[
 \frac1{\mathfrak m_n}\sum_{\substack{3\le p\le n+1\\p\text{ prime}}}
       \mathcal B_{\le p}(n)q_n(p;b)
 \ll
 \sum_{\substack{p\text{ odd prime},\ r\ge1\\ b\le d\le n}}
       \mathcal B_{\le p}(n)p^p2^dY(n,r,p).
\]
Choose an integer $D>8(1+b/2)$ depending only on $b$.
For $b\le d<D$, we have $p\le D$, so \eqref{eq:fixed-Y} and
Lemma~\ref{lem:minkowski-growth} give
\[
 \log\bigl(\mathcal B_{\le p}(n)p^p2^dY(n,r,p)\bigr)
 \le -\tfrac d2n\log n+O_D(n)
 \le -\tfrac b2n\log n+O_b(n).
\]
For $D\le d\le n$, the inequality $p\le d+1$ gives
$\log(p^p2^d)=O(dn)$. By \eqref{eq:uniform-Y} and
\eqref{eq:minkowski-growth}, there is an absolute constant $C>0$
such that, for $n$ large enough that $C-\tfrac18\log n<0$,
\[
 \begin{aligned}
 \log\bigl(\mathcal B_{\le p}(n)p^p2^dY(n,r,p)\bigr)
 &\le n\log n+dn\bigl(C-\tfrac18\log n\bigr)\\
 &\le n\log n+Dn\bigl(C-\tfrac18\log n\bigr)
 \le -\tfrac b2n\log n+O_b(n).
 \end{aligned}
\]
There are at most $n^2$ pairs $(p,r)$, so
\[
 \sum_{\substack{p\text{ odd prime},\ r\ge1\\b\le d\le n}}
      \mathcal B_{\le p}(n)p^p2^dY(n,r,p)
 \le n^2 e^{-bn\log n/2+O_b(n)}
 =e^{-bn\log n/2+O_b(n)}.
\]
This proves \eqref{eq:input-odd}.

Let $Y_2(n,r)$ be the gamma-product factor for involutions with
eigenspace dimensions $r$ and $n-r$, defined in
\eqref{eq:Y2-definition}. To prove \eqref{eq:input-involution}, we use
\eqref{eq:involution-endpoint-direct} to obtain
\[
 \frac{b_n(a)}{\mathfrak m_n}\le C2^{n+a}Y_2(n,a).
\]
For fixed $a$, Stirling's formula gives
\[
 \log\bigl(C2^{n+a}Y_2(n,a)\bigr)
 =-\sum_{j=n-a+1}^{n}\log\Gamma(j/2)+O_a(n)
 =-\tfrac a2n\log n+O_a(n).
\]

For \eqref{eq:input-gaussian}, take $S$, $K$, and $J$ as in the
definition of $g_n$ and put $s=\rank S$. The form
\[
 H(x,y)=(x,y)+\ii(x,Jy),\qquad \ii x=Jx,
\]
makes $K$ an integral Hermitian $\Z[\ii]$-lattice $T$ with unitary
isometry group $\Ugroup(T)=C_{\Ogroup(K)}(J)$. Since $\Z[\ii]$ is
principal, $T$ has a Gaussian basis, in which the underlying
quadratic Gram matrix is the realification of the Hermitian Gram
matrix. The Hermitian rank is $r=(n-s)/2$, and
\eqref{eq:projection-duality} gives
\[
 (\det T)^2=\det K=\det S\le128,\qquad \det T\le11.
\]
Since $n-s=2r$ and $n$ is even, we have $s\in\{0,2,4,6\}$.
Every class counted by $g_n$ admits at least one pair $(S,J)$, so
the mass of the triples $(L,S,J)$ bounds $g_n$ from above.
For fixed $S$ and $(K,J)$, the gluing mass is given by
\eqref{eq:hermitian-gluing-mass}, with
$\mathcal I=\operatorname{Isom}^{-}(D(S),D(K))$.
There are only finitely many possibilities for $S$ up to isometry,
and the number of anti-isometries is uniformly bounded since
$|D(S)|\le128$.
With $\mathcal G_r(D)$ as in Lemma~\ref{lem:gaussian-bounded-determinant},
we obtain, for an absolute constant $C$,
\[
 \frac{g_n}{\mathfrak m_n}
 \le \frac{C}{\mathfrak m_n}\sum_{s\in\{0,2,4,6\}}
     \sum_{[T]\in\mathcal G_{(n-s)/2}(11)}\frac1{|\Ugroup(T)|}
 \le e^{-n^2\log n/8+O(n^2)},
\]
where the last inequality is \eqref{eq:gaussian-bounded-relative}
with $2r=n-s=n+O(1)$.
\end{proof}

\begin{lemma}\label{lem:exceptional-classes}
For the set $\mathcal E_n$ defined in Section~\ref{sec:remainder-reduction},
\begin{equation}\label{eq:exceptional-classes}
              \frac{|\mathcal E_n|}{\mathfrak m_n}
                     \le e^{-4n\log n+O(n)}.
\end{equation}
\end{lemma}
\begin{proof}
For $[L]\in\mathcal L_{n,p}$ as in \eqref{eq:largest-prime-partition},
we have $P^+(|\Ogroup(L)|)=p$. The divisibility in
Lemma~\ref{lem:minkowski-growth} gives $|\Ogroup(L)|\le\mathcal B_{\le p}(n)$.
If $p\ge11$, Cauchy's theorem gives an isometry of order $p$.
Its coinvariant rank is at least $p-1\ge10$. Therefore
\[
 |\mathcal L_{n,p}|
 \le\mathcal B_{\le p}(n)\sum_{[L]\in\mathcal L_{n,p}}\frac1{|\Ogroup(L)|}
 \le\mathcal B_{\le p}(n)q_n(p;10).
\]
Summing over primes $p\ge11$ and applying \eqref{eq:input-odd} with $b=10$
gives
\[
 \frac1{\mathfrak m_n}\sum_{p\ge11}|\mathcal L_{n,p}|
 \le\frac1{\mathfrak m_n}\sum_{p\ge11}\mathcal B_{\le p}(n)q_n(p;10)
 \le e^{-5n\log n+O(n)}.
\]
For the remaining exceptional classes, \eqref{eq:small-prime-group-bound}
converts their mass into a count. Since $\mathcal B_{\le p}(n)\ge1$,
Proposition~\ref{prop:mass-input} gives
\[
 \frac{q_n(3;8)+q_n(5;8)+q_n(7;8)+b_n(8)+g_n}{\mathfrak m_n}
 \le e^{-4n\log n+O(n)}.
\]
Multiplying by the group-order bound and adding the contribution
from $p\ge11$ proves \eqref{eq:exceptional-classes}.
\end{proof}

Combining \eqref{eq:rho-upper-reduction} with
\eqref{eq:exceptional-classes} gives
\begin{equation}\label{eq:rho-upper}
 \rho_n\le e^{-4n\log n+O(n)}.
\end{equation}
Together with the lower bound in Section~\ref{sec:remainder-lower},
this proves \eqref{eq:rho-log-order}.

The equivalents in \eqref{eq:coefficient-equivalents}, proved in
Lemma~\ref{lem:fixed-means}, give, together with
\eqref{eq:alpha-growth} and \eqref{eq:rho-log-order},
\[
 \begin{aligned}
 \log\frac{a_r(n)}{a_1(n)}
   &=-\frac{r-1}{2}n\log n+O(n)\qquad(2\le r\le7),\\
 \log\frac{\rho_n}{a_1(n)}
   &=-\frac72n\log n+O(n).
 \end{aligned}
\]
Since $a_1(n)\to0$ by \eqref{eq:alpha-growth}, \eqref{eq:rho-identity}
now gives
\[
 \begin{aligned}
 \frac{h_n-2\mathfrak m_n}{\mathfrak m_n a_1(n)}
 &=1+\sum_{r=2}^7\frac{a_r(n)}{a_1(n)}+\frac{\rho_n}{a_1(n)}
 \longrightarrow1,\\
 \frac{h_n}{\mathfrak m_n}
 &=2+a_1(n)(1+o(1))\longrightarrow2 .
 \end{aligned}
\]
This proves \eqref{eq:main-equivalents}.

\begin{remark}\label{rem:rank-seven-truncation}
We truncate the expansion in \eqref{eq:main-expansion} at rank seven
because the conclusions of Lemmas~\ref{lem:small-moving-spaces}
and~\ref{lem:small-root-overlattices} can fail at rank eight.
Interchanging two $E_8$ summands gives an involution with
coinvariant lattice $E_8(2)$, whose minimum squared norm is four.
Also, adjoining the half-sum of the eight orthogonal roots of
$A_1^8$ gives a proper even overlattice with no roots in the added
coset. The primitive $A_1^8$ contribution in
\eqref{eq:rank-eight-lower} shows that the remainder reaches the
rank-eight logarithmic scale.

If we truncate the expansion at an integer rank $0\le m\le6$, then
\[
 \frac{h_n}{\mathfrak m_n}-2-\sum_{r=1}^{m}a_r(n)
 =\sum_{r=m+1}^{7}a_r(n)+\rho_n
 \sim a_{m+1}(n)
\]
by \eqref{eq:coefficient-equivalents} and \eqref{eq:rho-log-order}.

Let $a_8^{\mathrm{root}}(n)$ be the sum on the right of
\eqref{eq:root-coefficients} with $r=8$. For $n\ge24$, the sign
recovery in Lemma~\ref{lem:signed-weyl-count} applies to moving
ranks at most eight, since $n>16$. Thus $a_8^{\mathrm{root}}(n)$
counts the normalized contribution of distinct signed elements
outside $S_7(L)$. For every primitive
$S\simeq E_8(2)$ in $L$, \eqref{eq:projection-duality} gives
$\operatorname{pr}_S(L)=S'$, and $2S'=S$. Thus
$I_n-2\operatorname{pr}_S$ is an involution of $L$ with
coinvariant lattice $S$. Its two signed elements recover $S$
and are omitted by the root sums because $S$ has no roots.
Counting them as in \eqref{eq:rank-eight-lower} gives
\[
 \frac{2\mu_n^{\mathrm{pr}}(E_8(2))}{|\Ogroup(E_8(2))|}
 \le \rho_n-a_8^{\mathrm{root}}(n)
 \le \rho_n.
\]
By Lemma~\ref{lem:fixed-means} and \eqref{eq:rho-log-order},
both bounds have logarithm $-4n\log n+O(n)$.
\end{remark}

\appendix
\section{Uniform mass estimates}\label{app:mass-estimates}
We establish the mass estimates used in Proposition~\ref{prop:mass-input}
from Lemma~\ref{lem:summed-local-densities} and the quadratic and Hermitian
mass formulas. All local densities have the normalizations of
Section~\ref{sec:local-density-sums}.

\subsection{Sums of inverse local densities}\label{sec:local-density-sums}
The following bounds control the sums of local factors in the
mass estimates below. Set
\begin{equation}\label{eq:finite-gl-constant}
 c_*:=\prod_{j\ge1}(1-2^{-j})>0.
\end{equation}
For a prime $p$ and a nondegenerate symmetric matrix $H$ of size $r$
over $\Z_p$, put
\begin{equation}\label{eq:quadratic-local-density}
 \alpha_p(H)=\frac12\lim_{N\to\infty}
 p^{-Nr(r-1)/2}
 \#\{g\in\operatorname{Mat}_r(\Z/p^N\Z):
                       g^tHg\equiv H\pmod{p^N}\}.
\end{equation}
Let $F_0$ be a finite extension of $\Q_p$ with uniformizer $\varpi$
and residue field of cardinality $q$. Let $F$ be a quadratic field
extension of $F_0$ or $F_0\times F_0$, and write $\mathcal O$ for its
maximal order. Conjugation is the nontrivial field automorphism or the
exchange of factors, respectively, and $g^*$ is conjugate transpose.
Hermitian forms are linear in the first variable. In column coordinates
the Gram matrix $H$ represents the form
\[
 h(x,y)=y^*Hx.
\]
For a nondegenerate integral Hermitian matrix $H$ of size $r$, put
\begin{equation}\label{eq:hermitian-local-density}
 \beta(H)=\lim_{N\to\infty}q^{-Nr^2}
 \#\{g\in\operatorname{Mat}_r(\mathcal O/\varpi^N\mathcal O):
                    g^*Hg\equiv H\pmod{\varpi^N\mathcal O}\}.
\end{equation}
For lattices, these densities are evaluated on their local Gram matrices.

In the symmetric case, take $(A,\pi)=(\Z_p,p)$ and
$g^\dagger=g^t$. In the Hermitian case, take
$(A,\pi)=(\mathcal O,\varpi)$ and $g^\dagger=g^*$.
Let $\operatorname{Orb}_N(H)$ be the orbit of $H\bmod\pi^N A$
under $\GL_r(A/\pi^N A)$.

Write $\det H=\pi^v u$ with $v\ge0$ and $u$ a unit of the base
ring $\Z_p$ or $\mathcal O_{F_0}$. Let $N>v$. If
$g\in\operatorname{Mat}_r(A/\pi^N A)$ satisfies
$g^\dagger H g\equiv H\pmod{\pi^N A}$, taking determinants with
any lift of $g$ to $\operatorname{Mat}_r(A)$ gives
\[\pi^v u\bigl(\det(g^\dagger)\det g-1\bigr)\in\pi^N A.\]
That is to say, 
\[\det(g^\dagger)\det g-1\in\pi^{N-v}A\subseteq\pi A.\]
Since
$\pi(A/\pi^N A)$ is nilpotent, we have
\[
 \det(g^\dagger)\det g\in 1+\pi(A/\pi^N A)
 \subseteq (A/\pi^N A)^\times
 \quad\Longrightarrow\quad g\in\GL_r(A/\pi^N A).
\]
By orbit--stabilizer, the number of solutions is
\[
 \begin{aligned}
 &\#\{g\in\operatorname{Mat}_r(A/\pi^N A):
                    g^\dagger H g\equiv H\pmod{\pi^N A}\}\\
 &\qquad=
 \bigl|\operatorname{Stab}_{\GL_r(A/\pi^N A)}(H\bmod\pi^N A)\bigr|
 =\frac{|\GL_r(A/\pi^N A)|}{|\operatorname{Orb}_N(H)|}.
 \end{aligned}
\]
The normalized counts in \eqref{eq:quadratic-local-density} and
\eqref{eq:hermitian-local-density} stabilize for sufficiently large $N$
\cite[Definition~4.2.2 and the following paragraph]{Kirschmer}.
The identity is a solution at every level, so the stabilized values
are positive.

Invertible matrices lift from $A/\pi^N A$ to $A$, so each finite
orbit is the reduction of the corresponding integral orbit.
Distinct integral orbits are disjoint compact sets and have
positive distance in the $\pi$-adic metric on matrices.
For any fixed finite family of pairwise nonisometric matrices $H_i$,
there is therefore an $N_0$ such that
\[
 \operatorname{Orb}_N(H_i)\cap\operatorname{Orb}_N(H_j)
 =\varnothing\qquad(i\ne j,\ N\ge N_0).
\]

\begin{lemma}\label{lem:summed-local-densities}
Let $c_*$ be the constant in \eqref{eq:finite-gl-constant}.
\begin{enumerate}
\item For every prime $p$, integer $r\ge1$, and $0\le t\le r$,
\begin{equation}\label{eq:quadratic-summed-density}
 \sum_{\substack{[H]\\\rank(H\bmod p)=t}}\alpha_p(H)^{-1}
 \le\frac{2}{c_*^2\,p^{(r-t)(r-t+1)/2}}.
\end{equation}
The sum is over integral isometry classes of nondegenerate
symmetric matrices. If $p=2$ and the sum is restricted to even
unimodular matrices of rank $2h\ge2$, then
\begin{equation}\label{eq:even-unimodular-summed-density}
 \sum_{[H]\text{ even unimodular}}\alpha_2(H)^{-1}
 \le\frac{2^{1-2h}}{\prod_{j=1}^h(1-2^{-2j})}
 \le\frac{3}{2^{2h}}.
\end{equation}
\item For every $F/F_0$ as above and integer $r\ge1$,
\begin{equation}\label{eq:unitary-summed-density}
 \sum_{[H]}\beta(H)^{-1}\le c_*^{-2},
\end{equation}
where the sum is over integral isometry classes of nondegenerate
integral Hermitian matrices of size $r$. If $F/F_0$ is a ramified
quadratic field extension and $p$ is odd, let $\lambda$ be a uniformizer
of $F$. Then
\begin{equation}\label{eq:ramified-Hermitian-summed-density}
 \sum_{\substack{[H]\\\rank(H\bmod\lambda)=t}}\beta(H)^{-1}
 \le \frac{1}{c_*^2q^{(r-t)(r-t+1)/2}}
 \qquad(0\le t\le r).
\end{equation}
\end{enumerate}
\end{lemma}
\begin{proof}
In each case fix a finite family of pairwise nonisometric matrices $H_i$
satisfying the conditions of the assertion. For (i), put
\[
 \delta_{p,r}:=\prod_{j=1}^r(1-p^{-j})\ge c_*.
\]
Write $C_t(q)$ for the set of symmetric $r\times r$ matrices of rank $t$
over a finite field $\F_q$. For sufficiently large $N$, the orbits
$\operatorname{Orb}_N(H_i)$ are disjoint, and their elements reduce
to matrices in $C_t(p)$. Since
$|\GL_r(\Z/p^N\Z)|=p^{Nr^2}\delta_{p,r}$, orbit--stabilizer gives
\begin{equation}\label{eq:quadratic-orbit-sum}
 \sum_i\alpha_p(H_i)^{-1}
 =\frac{2}{\delta_{p,r}}\lim_{N\to\infty}
   p^{-Nr(r+1)/2}\sum_i|\operatorname{Orb}_N(H_i)|
 \le\frac{2}{\delta_{p,r}}\frac{|C_t(p)|}{p^{r(r+1)/2}}.
\end{equation}
For $a=r-t$, choosing the radical and the induced symmetric form
on the quotient gives
\begin{equation}\label{eq:symmetric-rank-proportion}
 \frac{|C_t(p)|}{p^{r(r+1)/2}}
 \le \genfrac{[}{]}{0pt}{}{r}{a}_p\,
       p^{t(t+1)/2-r(r+1)/2}
 \le \frac{1}{c_*p^{a(a+1)/2}},
\end{equation}
where the Gaussian binomial coefficient satisfies
\[
 \genfrac{[}{]}{0pt}{}{r}{a}_p
 =\prod_{j=1}^a\frac{p^{r-a+j}-1}{p^j-1}
 \le c_*^{-1}p^{a(r-a)}.
\]

For $p=2$, an even unimodular Gram matrix of size $2h$ reduces to
an invertible alternating matrix over $\F_2$. These matrices form
one congruence orbit, with stabilizer $\operatorname{Sp}_{2h}(\F_2)$.
Thus
\[
 \begin{aligned}
 \#\{\text{invertible alternating }2h\times2h
       \text{ matrices over }\F_2\}
 &=\frac{|\GL_{2h}(\F_2)|}{|\operatorname{Sp}_{2h}(\F_2)|},\\
 |\operatorname{Sp}_{2h}(\F_2)|
 &=2^{h(2h+1)}\prod_{j=1}^h(1-2^{-2j}).
 \end{aligned}
\]
Restricting the residue count in \eqref{eq:quadratic-orbit-sum}
to these matrices gives
\[
 \sum_i\alpha_2(H_i)^{-1}
 \le \frac{2^{1-2h}}{\prod_{j=1}^h(1-2^{-2j})}
 \le \frac{3}{2^{2h}}.
\]

For (ii), the integral Hermitian matrices form a free
$\mathcal O_{F_0}$-module $\mathscr H$ of rank $r^2$.
Since
\[
 \mathscr H\cap\varpi^N\operatorname{Mat}_r(\mathcal O)
 =\varpi^N\mathscr H,
\]
its image modulo $\varpi^N\mathcal O$ has $q^{Nr^2}$ elements and
is stable under $G_N=\GL_r(\mathcal O/\varpi^N\mathcal O)$.
Reduction to the residue field in each factor of $\mathcal O$ gives
\[
 |G_N|q^{-2Nr^2}=
 \begin{cases}
 \prod_{j=1}^r(1-q^{-2j}),&F/F_0\text{ an unramified field extension},\\
 \prod_{j=1}^r(1-q^{-j}),&F/F_0\text{ a ramified field extension},\\
 \prod_{j=1}^r(1-q^{-j})^2,&F=F_0\times F_0.
 \end{cases}
\]
Thus
\begin{equation}\label{eq:unitary-group-order-lower}
 |G_N|q^{-2Nr^2}\ge
 \begin{cases}
 c_*,   & \text{if $F/F_0$ is ramified},\\
 c_*^2, & \text{otherwise}.
 \end{cases}
\end{equation}
Orbit--stabilizer gives
\[
 \sum_i\beta(H_i)^{-1}
 =\lim_{N\to\infty}\frac{q^{Nr^2}}{|G_N|}
       \sum_i|\operatorname{Orb}_N(H_i)|
 \le c_*^{-2}.
\]
For ramified $F/F_0$ of odd residue characteristic, choose a
uniformizer $\pi_F$ and set $\lambda=\pi_F-\overline{\pi_F}$.
Since $\pi_F+\overline{\pi_F}\in\varpi\mathcal O_{F_0}$ and $2$
is a unit, $\lambda$ is a uniformizer with $\bar\lambda=-\lambda$.
The terms in $a+b\lambda$ for $a,b\in F_0$ have opposite valuation
parity when both are nonzero. Hence
\[\mathcal O=\mathcal O_{F_0}\oplus\lambda\mathcal O_{F_0}.\]
Since $(\lambda)$ is the maximal ideal of $\mathcal O$, the rank
of $H\bmod\lambda$ is independent of the uniformizer. Write
\[
 H=A+\lambda B,\qquad A^t=A,\quad B^t=-B,\qquad
 A,B\in\operatorname{Mat}_r(\mathcal O_{F_0}).
\]
Reduction modulo $\lambda$ maps
$\mathscr H/\varpi^N\mathscr H$ onto $\operatorname{Sym}_r(\F_q)$
with equal fibers. The orbits are disjoint for sufficiently large
$N$, and rank modulo $\lambda$ is constant on each orbit. Thus
\[
 \sum_i|\operatorname{Orb}_N(H_i)|
 \le q^{Nr^2}\frac{|C_t(q)|}{q^{r(r+1)/2}}.
\]
Using the ramified bound in \eqref{eq:unitary-group-order-lower} and
\eqref{eq:symmetric-rank-proportion} over $\F_q$, we obtain
\[
 \sum_i\beta(H_i)^{-1}
 =\lim_{N\to\infty}\frac{q^{Nr^2}}{|G_N|}
      \sum_i|\operatorname{Orb}_N(H_i)|
 \le\frac{|C_t(q)|}{c_*q^{r(r+1)/2}}
 \le\frac{1}{c_*^2q^{(r-t)(r-t+1)/2}}.
\]
Taking the supremum over finite families of distinct integral
isometry classes gives the full sums in (i) and (ii).
\end{proof}

\subsection{Odd-prime isometries}

Fix an odd prime $p$, and put
\[
 E=\Q(\zeta_p),\qquad K=\Q(\zeta_p+\zeta_p^{-1}),
 \qquad s=[K:\Q]=(p-1)/2,
\]
where $\zeta_p$ is a primitive $p$th root of unity. Let
$\mathcal O_E,\mathcal O_K$ be the rings of integers, and let
$\mathfrak P,\mathfrak p$ be their unique primes over $p$.
Put $\lambda=1-\zeta_p$, so $(\lambda)=\mathfrak P$. For the
absolute discriminant $D_K$ and the relative discriminant ideal
$\mathfrak d_{E/K}$, we have
\[
 D_K=p^{(p-3)/2},\qquad N_{K/\Q}(\mathfrak d_{E/K})=p.
\]
Hermitian lattices over $E$ are allowed to be finitely generated
projective $\mathcal O_E$-modules. Let $\gen(T)$ denote the genus of $T$
under local Hermitian isometry at every place. For a Hermitian
genus $\mathcal C$, define
\[
 \mathfrak m_{\mathcal C}^{\mathrm U}
 =\sum_{[T_0]\in\mathcal C}\frac1{|\Ugroup(T_0)|},
 \qquad \mathfrak m_T^{\mathrm U}=\mathfrak m_{\gen(T)}^{\mathrm U}.
\]

For $1\le r\le n/(p-1)$, set $d=r(p-1)$ and
\begin{equation}\label{eq:prime-Y}
 Y(n,r,p)=
 \frac{2^{d(2n-rp-3)/4}\pi^{d(2n-rp-1)/4}
 p^{r(2n-rp-1)/4}
 \left(\prod_{j=1}^{r}(j-1)!\right)^{(p-1)/2}}
 {\prod_{j=0}^{d/2-1}(n-d+2j)!}.
\end{equation}
See \cite[p.~53, (40)]{BannaiThesis}.

\subsubsection{Projection lattices and their genera}

Let $L$ be a positive definite even unimodular lattice of rank $n$ and
let $\sigma\in\Ogroup(L)$ have order $p$. Its fixed and coinvariant
spaces $V_0,V_1$ have dimensions $f=n-d$ and $d=r(p-1)$. Write
$(\, ,\, )$ for the bilinear form of $L$ extended to $L\otimes\Q$.
For $i=0,1$, let $\operatorname{pr}_i$ be the orthogonal projection
onto $V_i$, and put
\[
 L_i=L\cap V_i\quad\text{and}\quad N_i=\operatorname{pr}_i L.
\]
Endow $N_0$ with
$(x,y)\mapsto p(x,y)$. Let $\zeta_p$ act on $V_1$ as $\sigma$ and
endow $N_1$ with
\[
 H(x,y)=\sum_{j=0}^{p-1}(\sigma^{-j}x,y)\zeta_p^j.
\]
For the projection forms and related mass estimates, see Bannai
\cite[Propositions~3.2--3.4, 3.11--3.12 and Lemma~3.13]{BannaiThesis}.
For
the gluing construction, see Quebbemann \cite[(2.1)--(2.2), pp.~161--162]{Quebbemann1981}.
As an $\mathcal O_E$-module, a Hermitian lattice $T$ admits a
decomposition
\[
 T=\bigoplus_{i=1}^r\mathfrak a_i v_i,
\]
where the $v_i$ form an $E$-basis of $T\otimes_{\mathcal O_E}E$
and the $\mathfrak a_i$ are nonzero fractional $\mathcal O_E$-ideals.
The pairs $(\mathfrak a_i,v_i)$ form a pseudo-basis. The determinant
ideal of $T$ is
\[
 \delta T=(\det(H(v_i,v_j)))
                  \prod_{i=1}^r\mathfrak a_i\overline{\mathfrak a_i},
\]
where $H$ denotes the Hermitian form of $T$.

Since $f$ is even, a nonzero fixed space has dimension at least two.

\begin{lemma}\label{lem:odd-prime-projections}
Suppose $f\ge2$. The quadratic lattice $N_0$ is even, and the Hermitian lattice $N_1$
is integral and totally positive definite. The quotients $N_0/L_0$
and $N_1/L_1$ are $\F_p$-vector spaces of a common dimension $t$, with
\[
 0\le t\le\min(f,r),\qquad t\equiv r\pmod2.
\]
Reduction modulo $p$ and $\lambda$, respectively, induces isometric
nondegenerate symmetric forms on these two quotients. Moreover,
\begin{equation}\label{eq:local-projection-data}
 \det N_0=p^{f-t},\qquad N_{E/\Q}(\delta N_1)=p^{r-t}.
\end{equation}

For fixed $f,r,t$, the local classes of $N_0$ at $2$ and $p$ and
of $N_1$ at $\mathfrak p$ determine the pair of projection genera.
Fix a pair of such genera and let $\mathcal I$ be the set of
isometries between the induced forms on $N_0/L_0$ and $N_1/L_1$.

Let $[(M,u)]$ range over the isometry classes of pairs with
$[M]\in\mathcal L_n$ and $u\in\Ogroup(M)$ of order $p$ giving
these projection genera. Let $[M]$ range over the distinct underlying
lattice classes. Then
\[
 \frac{1}{\mathfrak m_n}\sum_{[M]}\frac{1}{|\Ogroup(M)|}
 \le \frac{1}{\mathfrak m_n}\sum_{[(M,u)]}
      \frac{1}{|C_{\Ogroup(M)}(u)|}
 \le X,\qquad
 X=\frac{|\mathcal I|\,\mathfrak m_{N_0}\mathfrak m_{N_1}^{\mathrm U}}
         {\mathfrak m_n}.
\]
\end{lemma}

\begin{proof}
Since $p\operatorname{pr}_0=\sum_{j=0}^{p-1}\sigma^j$, for $z,w\in L$
we have
\[
 \begin{aligned}
 p(\operatorname{pr}_0z,\operatorname{pr}_0w)
   &=\sum_{j=0}^{p-1}(\sigma^jz,w)\in\Z,\\
 p(\operatorname{pr}_0z,\operatorname{pr}_0z)
   &=(z,z)+2\sum_{j=1}^{(p-1)/2}(z,\sigma^jz)\in2\Z.
 \end{aligned}
\]
For each embedding $\tau:E\hookrightarrow\mathbb C$, write $x_\tau$
for the orthogonal projection of $x\in V_1$ onto the
$\tau(\zeta_p)$-eigenspace of $\sigma$ for the induced Hermitian inner
product. The projection is given by
\[
 x_\tau=\frac1p\sum_{j=0}^{p-1}\tau(\zeta_p)^j\sigma^{-j}x.
\]
Extending $(\, ,\, )$ complex bilinearly, we obtain
\[
 \tau\bigl(H(x,y)\bigr)=p(x_\tau,\overline{y_\tau}),
 \qquad
 \tau\bigl(H(x,x)\bigr)=p\|x_\tau\|^2.
\]
Together with $H(\zeta_p x,y)=\zeta_p H(x,y)$, these identities
show that $H$ is Hermitian, linear in its first variable, and
totally positive definite. Summing the first
identity over all embeddings $\tau$ gives
\[
 \operatorname{Tr}_{E/\Q}H(x,y)=p(x,y).
\]
For $x=\operatorname{pr}_1z$ and $y=\operatorname{pr}_1w$ with
$z,w\in L$, the fixed-space terms cancel in the defining sum for $H$,
since $\sum_{j=0}^{p-1}\zeta_p^j=0$.
Thus $H(x,y)\in\mathcal O_E$.

By \eqref{eq:projection-duality}, the duals $L_i'$ for the original
pairings and the maps induced by projection satisfy
\[
 N_i=L_i',\qquad
 \overline{\operatorname{pr}}_i\colon
 L/(L_0\oplus L_1)\xrightarrow{\sim}N_i/L_i
 \qquad(i=0,1).
\]
See also \cite[Lemma~5.2]{Nebe2021}. We have
\[
 pN_0=\Bigl(\sum_{j=0}^{p-1}\sigma^j\Bigr)L\subseteq L_0,
 \qquad
 \lambda N_1=(1-\sigma)L\subseteq L_1.
\]
The common quotient therefore has dimension $t$ over $\F_p$, with
$0\le t\le\min(f,r)$. The dual of the scaled form on $N_0$ is
$p^{-1}L_0$. With the Hermitian dual
\[
 N_1^\#=\{x\in V_1:H(x,N_1)\subseteq\mathcal O_E\},
\]
the original-form dual of $N_1$ is $\lambda N_1^\#$, since
$\lambda p^{-1}\mathcal O_E$ is the trace dual of $\mathcal O_E$.
Consequently,
\[
 L_1=\lambda N_1^\#.
\]
In a local basis the dual is given
by the inverse Gram matrix, so taking additive indices gives
\[
 \det N_0=[p^{-1}L_0:N_0]=p^{f-t},\qquad
 N_{E/\Q}(\delta N_1)=[N_1^\#:N_1]=p^{r-t}.
\]
Since $\mathfrak p$ ramifies in $E/K$, the determinant of a Hermitian
Gram matrix, which lies in $K$, has even $\mathfrak P$-valuation.
Each $\mathfrak a_i\overline{\mathfrak a_i}$ also has even
$\mathfrak P$-valuation, so $r-t$ is even.

For $x\in N_0$ and $y\in N_1$, the duality relations give
\[
 p(x,N_0)\subseteq p\Z\iff x\in L_0,\qquad
 H(y,N_1)\subseteq\lambda\mathcal O_E\iff y\in L_1.
\]
The radicals of the reduced forms are therefore $L_0/pN_0$ and
$L_1/\lambda N_1$, respectively, so both reductions have rank $t$.
For $z,w\in L$, the identity
\[
 H(\operatorname{pr}_1z,\operatorname{pr}_1w)\bmod\lambda
 =\sum_{j=0}^{p-1}(\sigma^{-j}z,w)\bmod p
 =p(\operatorname{pr}_0z,\operatorname{pr}_0w)\bmod p
\]
identifies the nondegenerate forms on $N_0/L_0$ and $N_1/L_1$.

Fix $f,r,t$. For every prime $\ell\ne p$,
\eqref{eq:local-projection-data} gives
\[
 \det N_0=p^{f-t}\in\Z_\ell^\times.
\]
Thus $N_0$ is unimodular at $\ell$. For $\ell\notin\{2,p\}$,
its local isometry class is determined by its rank and determinant.
At $2$, it is even unimodular.

By \eqref{eq:local-projection-data}, $N_1$ is unimodular at each
finite place $\mathfrak l\ne\mathfrak p$ of $K$. At every such place,
$E/K$ is unramified or split, so the unimodular local class is
determined by the rank $r$. See
\cite[Theorem~2.4.1 and Proposition~3.3.5]{Kirschmer}.

Since the signatures at infinity are fixed, the pair of projection
genera is determined by the local isometry classes
\[
 \bigl[N_0\otimes_{\Z}\Z_2\bigr],\qquad
 \bigl[N_0\otimes_{\Z}\Z_p\bigr],\qquad
 \bigl[N_1\otimes_{\mathcal O_K}\mathcal O_{K_{\mathfrak p}}\bigr].
\]

The isometry of the projection quotients is
\[
 \varphi=\overline{\operatorname{pr}}_1
             \overline{\operatorname{pr}}_0^{-1}\in\mathcal I.
\]
The inverse image of its graph in $N_0\oplus N_1$ recovers the pair
$(L,\sigma)$ with $\sigma=1\oplus\zeta_p$ and pairing
\[
 ((x_0,x_1),(y_0,y_1))=(x_0,y_0)+p^{-1}\operatorname{Tr}_{E/\Q}H(x_1,y_1).
\]
Here $(x_0,y_0)$ is the original form on $V_0$. For a pair of
representatives $M_0,M_1$ in the two genera,
$\Ogroup(M_0)\times\Ugroup(M_1)$ acts on the $|\mathcal I|$
isometries of the corresponding quotients. The graph associated with a pair $(M,u)$ has stabilizer
isomorphic to $C_{\Ogroup(M)}(u)$. Each underlying lattice class
occurs in at least one such pair, and
$|C_{\Ogroup(M)}(u)|\le|\Ogroup(M)|$. Allowing all graph orbits in \eqref{eq:mass-orbit-stabilizer} gives
\[
 \begin{aligned}
 \frac{1}{\mathfrak m_n}\sum_{[M]}\frac{1}{|\Ogroup(M)|}
 &\le \frac{1}{\mathfrak m_n}\sum_{[(M,u)]}
       \frac{1}{|C_{\Ogroup(M)}(u)|}\\
 &\le \frac{1}{\mathfrak m_n}
       \sum_{[M_0]\in\gen(N_0),\;[M_1]\in\gen(N_1)}
       \frac{|\mathcal I|}{|\Ogroup(M_0)|\,|\Ugroup(M_1)|}
 =X.
 \end{aligned}
\]
\end{proof}

\subsubsection{Local factors}

For a prime $\ell$ and an integer $a\ge0$, put
\begin{equation}\label{eq:local-P-product}
 P_\ell(a)=\prod_{j=1}^a(1-\ell^{-2j}).
\end{equation}
For a pair of projection genera as in
Lemma~\ref{lem:odd-prime-projections}, define
\begin{equation}\label{eq:local-F-definition}
 F_p(N_0,N_1)
 =\frac{|\mathcal I|\,p^{(f-t)(f+1)/2+r(r-t)/2}}
        {\alpha_p(N_0)\beta_{\mathfrak p}(N_1)}.
\end{equation}
Here $\alpha_p(N_0)$ is obtained by applying
\eqref{eq:quadratic-local-density} to the $\Z_p$-Gram matrix of
the scaled pairing $p(\, ,\, )$ on $N_0$. The Hermitian density
$\beta_{\mathfrak p}(N_1)$ is obtained by applying
\eqref{eq:hermitian-local-density} to a local Gram matrix of $H$
on $N_1$, with $F_0=K_{\mathfrak p}$ and $F=E_{\mathfrak P}$.

\begin{lemma}\label{lem:odd-prime-local-F}
For fixed $f,r,t$ with $f\ge2$, the sum over the pairs of projection
genera satisfies
\begin{equation}\label{eq:local-F}
 \sum_{\text{projection genus pairs}}
       \frac{F_p(N_0,N_1)}{\alpha_2(N_0)}
 \le\frac{18p^{(ft+rt-t^2-r)/2}}{c_*^4\,2^f}.
\end{equation}
\end{lemma}

\begin{proof}
If $\mathcal I$ is nonempty, its cardinality is the order of the
orthogonal group of either nondegenerate quotient. The finite
orthogonal group orders give $|\mathcal I|\le3p^{t(t-1)/2}$, including
$t=0$. See \cite[Lemma~4.2.5]{Kirschmer}.

By Lemma~\ref{lem:odd-prime-projections}, the local classes of
$N_0$ at $2$ and $p$ and of $N_1$ at $\mathfrak p$ determine the
pair of projection genera. We enlarge the sum by allowing these
three local classes to vary independently, dropping the requirement
that the induced forms on $N_0/L_0$ and $N_1/L_1$ be isometric.

Let $[H_2]$, $[H_p]$, and $[H_{\mathfrak p}]$ denote the
isometry classes in the three local sums. The quadratic matrix
$H_2$ is even unimodular of rank $f$. The quadratic matrix $H_p$
and the Hermitian matrix $H_{\mathfrak p}$ are nondegenerate and
integral, of ranks $f$ and $r$, respectively, with
\[
 \rank(H_p\bmod p)=\rank(H_{\mathfrak p}\bmod\lambda)=t.
\]
Using \eqref{eq:local-F-definition} and
$|\mathcal I|\le3p^{t(t-1)/2}$, we obtain
\[
 \begin{aligned}
 \sum_{\text{projection genus pairs}}
       \frac{F_p(N_0,N_1)}{\alpha_2(N_0)}
 &\le 3p^{\{(f-t)(f+1)+r(r-t)+t(t-1)\}/2}\\
 &\quad{}\times
 \Bigl(\sum_{[H_2]}\alpha_2(H_2)^{-1}\Bigr)
 \Bigl(\sum_{[H_p]}\alpha_p(H_p)^{-1}\Bigr)
 \Bigl(\sum_{[H_{\mathfrak p}]}\beta(H_{\mathfrak p})^{-1}\Bigr).
 \end{aligned}
\]

The residue field at $\mathfrak p$ is $\F_p$. The three local
density bounds are
\[
 \begin{aligned}
 \sum_{[H_2]}\alpha_2(H_2)^{-1}
 &\le \frac{3}{2^f}
 &&\text{by }\eqref{eq:even-unimodular-summed-density},\\
 \sum_{[H_p]}\alpha_p(H_p)^{-1}
 &\le \frac{2}{c_*^2p^{(f-t)(f-t+1)/2}}
 &&\text{by }\eqref{eq:quadratic-summed-density},\\
 \sum_{[H_{\mathfrak p}]}\beta(H_{\mathfrak p})^{-1}
 &\le \frac{1}{c_*^2p^{(r-t)(r-t+1)/2}}
 &&\text{by }\eqref{eq:ramified-Hermitian-summed-density}.
 \end{aligned}
\]
Substituting these three bounds gives \eqref{eq:local-F}.
\end{proof}

At the unramified primes of $K$, the unitary density of the
unimodular projection is
\[
 \beta_{\mathfrak l}(N_1)
 =\prod_{i=1}^r(1-\chi(\mathfrak l)^iN\mathfrak l^{-i}),
 \qquad
 \mathcal U_r=\prod_{\mathfrak l\ne\mathfrak p}
                       \beta_{\mathfrak l}(N_1)^{-1},
\]
where $\chi$ is the quadratic Hecke character of $E/K$ and
$N\mathfrak l=|\mathcal O_K/\mathfrak l|$. See
\cite[Theorem~4.2.4 and Lemma~4.2.5]{Kirschmer}.
For the $i=1$ factors in $\mathcal U_r$, taking $z\downarrow1$ in
the Euler product and the Dirichlet $L$-function factorization
of $\zeta_E(z)/\zeta_K(z)$ gives
\[
 \mathcal U_1=L_K(1,\chi)
   =\prod_{\substack{\psi\bmod p\\\psi(-1)=-1}}L(1,\psi).
\]
Since each odd character $\psi$ is nonprincipal, orthogonality
of Dirichlet characters gives $\sum_{a\bmod p}\psi(a)=0$.
The partial sums of $\psi$ are therefore bounded in absolute
value by $p$, and summation by parts gives $|L(1,\psi)|\le p$.
Since $\sum_{i\ge2}\log\zeta(i)\le\sum_{i\ge2}(\zeta(i)-1)=1$,
\begin{equation}\label{eq:local-B}
 \mathcal U_r\le p^s\prod_{i=2}^r\zeta(i)^s\le(ep)^s.
\end{equation}

\begin{lemma}\label{lem:odd-prime-local-A}
For $f\ge2$, let $\chi_0$ be the quadratic Dirichlet character
of $(-1)^{f/2}\det N_0$, with $\chi_0=1$ for a square. Then
\begin{equation}\label{eq:local-A}
 A_{\mathrm{odd}}(N_0)
 :=\prod_{\ell\ne2,p}\frac{\alpha_\ell(L)}{\alpha_\ell(N_0)}
 \le L^{(2p)}(f/2,\chi_0)\le\frac32p.
\end{equation}
\end{lemma}

\begin{proof}
Both lattices are unimodular at $\ell\ne2,p$. Since the signed
determinant of $L$ is $1$, the local density formulas
\cite[\S3.2, (10)]{GritsenkoHulekSankaran2007} give
\[
 \frac{\alpha_\ell(L)}{\alpha_\ell(N_0)}
 =\frac{(1-\ell^{-n/2})\prod_{j=f/2}^{n/2-1}(1-\ell^{-2j})}
        {1-\chi_0(\ell)\ell^{-f/2}}.
\]
The product of the numerators converges absolutely and is at most
one. This gives the first inequality in \eqref{eq:local-A}, with
the Euler product for $f=2$ interpreted as the limit from real
arguments greater than one. For $f\ge4$,
\[
 L^{(2p)}(f/2,\chi_0)\le\zeta(f/2)\le\zeta(2)<p.
\]
For $f=2$, an even Gram matrix of odd determinant has odd
off-diagonal entry, so its determinant is $3$ modulo $4$. By \eqref{eq:local-projection-data},
\[
 p^{2-t}\equiv3\pmod4
 \quad\Longrightarrow\quad t=1,\quad p\equiv3\pmod4,
 \quad\chi_0=\chi_{-p}.
\]
Since $\chi_{-p}$ is odd modulo $p$, the character-sum bound
gives $L(1,\chi_{-p})\le p$. Hence
\[
 L^{(2p)}(1,\chi_{-p})
 =\bigl(1-\chi_{-p}(2)/2\bigr)L(1,\chi_{-p})\le\tfrac32p.
\]
\end{proof}

Recall that $\alpha_\ell(L)$ is the local density of
$L\otimes_{\Z}\Z_\ell$, obtained by applying
\eqref{eq:quadratic-local-density} to a Gram matrix of this
$\Z_\ell$-lattice. Since $L$ is even unimodular of rank $n$, we have
\begin{equation}\label{eq:ambient-local-densities}
 \alpha_\ell(L)\le1\quad(\ell\text{ odd}),\qquad
 \alpha_2(L)=2^n(1-2^{-n/2})P_2(n/2-1)\le2^n.
\end{equation}
See \cite[\S3.2, (10)--(11)]{GritsenkoHulekSankaran2007}.

\subsubsection{The global mass estimate}

\begin{lemma}\label{lem:odd-prime-mass}
Let $n$ be a positive multiple of eight, $p$ an odd prime, and $b\ge2$
an integer. Then
\begin{equation}\label{eq:prime-weighted-direct}
 \frac{q_n(p;b)}{\mathfrak m_n}
 \le64c_*^{-4}p^p
 \sum_{\substack{1\le r\le n/(p-1)\\r(p-1)\ge b}}
                  2^{r(p-1)}Y(n,r,p).
\end{equation}
\end{lemma}

\begin{proof}
For a positive definite integral quadratic lattice $N$ of rank
$j\ge2$ and an integral totally positive definite Hermitian lattice
$T$ of rank $r$ over $E$, the mass formulas are
\begin{align}
 \mathfrak m_N
 &=2(\det N)^{(j+1)/2}\pi^{-j(j+1)/4}
       \prod_{i=1}^j\Gamma(i/2)\prod_\ell\alpha_\ell(N)^{-1},
                                                    \label{eq:quadratic-genus-mass}\\
 \mathfrak m_T^{\mathrm U}
 &=2D_K^{r^2/2}N_{K/\Q}(\mathfrak d_{E/K})^{r(r+1)/4}
       N_{E/\Q}(\delta T)^{r/2}
       \left(\prod_{j=1}^r\frac{(j-1)!}{(2\pi)^j}\right)^s
       \prod_{\mathfrak l}\beta_{\mathfrak l}(T)^{-1}.
                                                    \label{eq:local-mass-formulas}
\end{align}
See \cite[Definition~4.2.2 and Theorem~4.2.3]{Kirschmer} and
\cite[Definition~3.5 and Theorem~10.20]{GanYu2000}. The determinant
factor in the Hermitian formula uses the additive index
$N_{E/\Q}(\delta T)=[T^\#:T]$.

Fix $r$, and put $d=r(p-1)$ and $f=n-d$. The duplication formula gives
\[
 \left(\prod_{i=f+1}^n\Gamma(i/2)\right)^{-1}
 =\prod_{j=0}^{d/2-1}\frac{2^{f+2j}}{\sqrt\pi\,(f+2j)!}.
\]
Substituting $D_K=p^{(p-3)/2}$ and
$N_{K/\Q}(\mathfrak d_{E/K})=p$ gives
\begin{equation}\label{eq:odd-prime-mass-product}
 \begin{aligned}
 &D_K^{r^2/2}N_{K/\Q}(\mathfrak d_{E/K})^{r(r+1)/4}
   \pi^{\{n(n+1)-f(f+1)\}/4}\\
 &\qquad{}\times
   \left(\prod_{j=1}^r\frac{(j-1)!}{(2\pi)^j}\right)^s
   \left(\prod_{i=f+1}^n\Gamma(i/2)\right)^{-1}
 =\frac{Y(n,r,p)}{p^{r(f-1)/2}}.
 \end{aligned}
\end{equation}
For $f\ge2$, the projection determinants in
\eqref{eq:local-projection-data} and the factors at $p,\mathfrak p$
combine with $|\mathcal I|$ to give $F_p(N_0,N_1)$ as in
\eqref{eq:local-F-definition}. Substituting the mass formulas in
the definition of $X$ in Lemma~\ref{lem:odd-prime-projections} gives
\begin{equation}\label{eq:local-factorization}
 X=\frac{2Y(n,r,p)}{p^{r(f-1)/2}}F_p(N_0,N_1)
    \frac{\alpha_p(L)\alpha_2(L)}{\alpha_2(N_0)}
    A_{\mathrm{odd}}(N_0)\mathcal U_r.
\end{equation}
For fixed $r,t$, let $X_{r,t}$ be the sum of $X$ over the
admissible pairs of projection genera. By
\eqref{eq:local-F}, \eqref{eq:local-B}, \eqref{eq:local-A}, and
\eqref{eq:ambient-local-densities},
\begin{equation}\label{eq:local-single-pair-bound}
 \begin{aligned}
 X_{r,t}
 &\le \frac{2Y(n,r,p)}{p^{r(f-1)/2}}\,2^n\,\tfrac{3p}{2}(ep)^s
       \,\frac{18p^{(ft+rt-t^2-r)/2}}{c_*^4\,2^f}\\
 &=54c_*^{-4}p(ep)^s2^dY(n,r,p)p^{-(r-t)(f-t)/2}.
 \end{aligned}
\end{equation}
Let $t_0$ be the largest integer of parity $r$ in $[0,\min(r,f)]$.
All admissible $t$ have the form
$t_0-2j$ with $j\ge0$, so $r-t,f-t\ge2j$. Thus
\[
 \sum_{\substack{0\le t\le\min(r,f)\\t\equiv r\ (2)}}
 p^{-(r-t)(f-t)/2}
 \le\sum_{j\ge0}p^{-2j^2}\le\frac1{1-p^{-2}}\le\frac98.
\]
By Lemma~\ref{lem:odd-prime-projections}, the sum of $X_{r,t}$
over $t$ bounds the normalized mass at fixed $r$.

If $f=0$, then $N_1=L$. The Hermitian form and trace-duality
calculation in the proof of Lemma~\ref{lem:odd-prime-projections}
also apply when $V_0=0$. Since $L$ is unimodular, we obtain
$N_1=\lambda N_1^\#$, so the reduction of $H$ modulo $\lambda$
has rank zero and
\[
 N_{E/\Q}(\delta N_1)=[\lambda^{-1}N_1:N_1]=p^r.
\]
Thus $\delta N_1=\mathfrak P^r$. Its $\mathfrak P$-valuation is
even, so $r$ is even.
See also \cite[Proposition~4.1 and Lemma~4.4]{BannaiThesis}.

Let $\mathcal C$ range over the Hermitian genera arising from pairs
$(L,\sigma)$ with $f=0$. For a lattice $T$ in such a genus, with
Hermitian form $H_T$, put
\[
 L_T=(T,p^{-1}\operatorname{Tr}_{E/\Q}H_T),
 \qquad \sigma_T(x)=\zeta_p x.
\]
The trace lattice $L_T$ is locally isometric to $L$ and is therefore
even unimodular. An isometry of $L_T$ commuting with $\sigma_T$
is $\mathcal O_E$-linear. The trace pairing on $E$ is nondegenerate,
so $\mathcal O_E$-linearity and preservation of the trace form imply
preservation of $H_T$. Conversely, every element of $\Ugroup(T)$
commutes with $\sigma_T$ and preserves the trace form. Thus
\[
 \Ugroup(T)=C_{\Ogroup(L_T)}(\sigma_T).
\]

At every finite place $\mathfrak l\ne\mathfrak p$, the lattices
in these genera are unimodular and $E/K$ is unramified or split, so the unimodular local class is
unique. The signatures are prescribed, so distinct genera
$\mathcal C$ give distinct local classes at $\mathfrak p$.

By \eqref{eq:quadratic-genus-mass}, \eqref{eq:local-mass-formulas}, and
\eqref{eq:odd-prime-mass-product} at $f=0$, we have
\[
 \frac{\mathfrak m_{\mathcal C}^{\mathrm U}}{\mathfrak m_n}
 = \bigl(Y(n,r,p)p^{r/2}\bigr)(p^r)^{r/2}
   \mathcal U_r\,\beta_{\mathfrak p}(\mathcal C)^{-1}
   \prod_\ell\alpha_\ell(L).
\]
The residue field at $\mathfrak p$ is $\F_p$. Applying
\eqref{eq:ramified-Hermitian-summed-density} with $t=0$ gives
\[
 \sum_{\mathcal C}\beta_{\mathfrak p}(\mathcal C)^{-1}
 \le c_*^{-2}p^{-r(r+1)/2}.
\]
Consequently, by \eqref{eq:local-B} and
\eqref{eq:ambient-local-densities},
\[
 \sum_{\mathcal C}\frac{\mathfrak m_{\mathcal C}^{\mathrm U}}{\mathfrak m_n}
 \le c_*^{-2}Y(n,r,p)\mathcal U_r\prod_\ell\alpha_\ell(L)
 \le c_*^{-2}(ep)^s2^nY(n,r,p).
\]

For fixed $r$, let $M_r$ be the normalized mass of the lattice classes
admitting an isometry of order $p$ with coinvariant rank $d=r(p-1)$.
Each such class occurs in at least one of the pairs counted above.
Since $d=n$ when $f=0$, the two estimates give
\[
 M_r\le (ep)^s2^dY(n,r,p)
 \begin{cases}
  54\cdot\tfrac98\,c_*^{-4}p, & f\ge2,\\
  c_*^{-2}, & f=0.
 \end{cases}
\]
Since $0<c_*<1$ and $p\ge3>e$, we have $p(ep)^s\le p^{2s+1}=p^p$
and obtain
\[
 \frac{q_n(p;b)}{\mathfrak m_n}
 \le \sum_{\substack{1\le r\le n/(p-1)\\r(p-1)\ge b}} M_r
 \le 64c_*^{-4}p^p
      \sum_{\substack{1\le r\le n/(p-1)\\r(p-1)\ge b}}
      2^{r(p-1)}Y(n,r,p).
\]
\end{proof}

\subsection{The two eigenspaces of an involution}\label{app:involutions}

For $2\le r\le n/2$, put
\begin{equation}\label{eq:Y2-definition}
 Y_2(n,r)=2^{r(n-r-1)/2}\pi^{r(n-r)/2}
 \frac{\prod_{j=1}^{n-r}\Gamma(j/2)\prod_{j=1}^r\Gamma(j/2)}
      {\prod_{j=1}^{n}\Gamma(j/2)}.
\end{equation}
See \cite[p.~53, (39)]{BannaiThesis}.

\begin{lemma}\label{lem:involution-mass}
There is an absolute constant $C>0$ such that, for all sufficiently
large multiples $n$ of eight and all integers $2\le a\le n/2$,
\begin{equation}\label{eq:involution-endpoint-direct}
 \frac{b_n(a)}{\mathfrak m_n}\le C\,2^{n+a}Y_2(n,a).
\end{equation}
\end{lemma}
\begin{proof}
For a lattice counted by $b_n(a)$, choose an involution whose two
eigenspaces both have dimension at least $a$. Replace it by its
negative if needed, and denote the resulting involution by $\sigma$.
Let $V_0,V_1$ be its positive and negative eigenspaces, of dimensions
$f=n-r$ and $a\le r\le n/2$, respectively.
For $i=0,1$, let $\operatorname{pr}_i$ be the orthogonal projection
onto $V_i$, and put
\[
 L_i=L\cap V_i,\qquad N_i=\operatorname{pr}_i L.
\]
Equip each $N_i$ with twice the original pairing
\cite[\S7]{BannaiThesis}. Since
$2\operatorname{pr}_i=I_n+(-1)^i\sigma$, projection duality gives
\[
 2N_i\subseteq L_i\subseteq N_i=L_i',\qquad
 N_i/L_i\simeq L/(L_0\oplus L_1)\simeq\F_2^t
\]
for some $0\le t\le r$, where $L_i'$ is taken with the original pairing.
The rescaled $N_i$ is integral and has dual $\frac12 L_i$, so
\[
 \det N_0=2^{f-t},\qquad \det N_1=2^{r-t},\qquad
 \operatorname{rad}(N_i/2N_i)=L_i/2N_i.
\]
In particular, both reductions have rank $t$.

Let $\mathcal I$ be the set of bilinear isometries between the
induced nondegenerate forms on $N_0/L_0$ and $N_1/L_1$. The $j$th
image of a basis must satisfy $j-1$ independent pairing conditions
from the preceding images. Thus
\begin{equation}\label{eq:local-gluing-two}
 |\mathcal I|\le\prod_{j=1}^t2^{t-j+1}=2^{t(t+1)/2}.
\end{equation}
An admissible gluing is the inverse image of the graph of an
element of $\mathcal I$ in $N_0\oplus N_1$, with half the rescaled
pairing. Any further quadratic conditions restrict the admissible
graphs. By \eqref{eq:mass-orbit-stabilizer}, the normalized mass
of the pairs $(L,\sigma)$ for fixed projection genera is at most
\[
 \frac{|\mathcal I|\,\mathfrak m_{N_0}\mathfrak m_{N_1}}
      {\mathfrak m_n}.
\]

For $N=N_0,N_1$ of rank $j$, the odd-prime densities are
\[
 \alpha_\ell(N)=
 \begin{cases}
 P_\ell((j-1)/2),&j\text{ odd},\\
 (1-\chi_N(\ell)\ell^{-j/2})P_\ell(j/2-1),&j\text{ even},
 \end{cases}
\]
where $\chi_N$ is the signed-determinant character and $P_\ell$
is defined by \eqref{eq:local-P-product}
\cite[\S3.2, (10)]{GritsenkoHulekSankaran2007}.
For $j=2$, the determinant is a power of $2$, so the inverse
Euler product of the character factors is $L(1,\chi_{-4})$ or
$L(1,\chi_{-8})$, with the product taken as
the limit from real arguments greater than one. For even $j\ge4$,
it is at most $\zeta(2)$. Using \eqref{eq:ambient-local-densities}
and the convergence of $\prod_{j\ge1}\zeta(2j)$, we obtain
\[
 \prod_{\ell\ne2}
 \frac{\alpha_\ell(L)}{\alpha_\ell(N_0)\alpha_\ell(N_1)}
 \ll 1.
\]
The odd local classes are determined by rank and determinant.
For fixed $n,r,t$, distinct projection genera therefore have
distinct local classes at two. Lemma~\ref{lem:summed-local-densities}(i)
gives
\[
 \sum_{\text{projection genus pairs}}
 \frac{(\det N_0)^{(f+1)/2}(\det N_1)^{(r+1)/2}}
      {\alpha_2(N_0)\alpha_2(N_1)}
 \le 4c_*^{-4}2^{t(n-2t)/2}.
\]

For fixed $r,t$, let $X_t$ be the normalized mass of the pairs
$(L,\sigma)$. In the ratio of the quadratic masses
$\mathfrak m_{N_0}\mathfrak m_{N_1}/\mathfrak m_n$,
\eqref{eq:quadratic-genus-mass} gives the factor
\[
 2\pi^{rf/2}
 \frac{\prod_{j=1}^{f}\Gamma(j/2)\prod_{j=1}^{r}\Gamma(j/2)}
      {\prod_{j=1}^{n}\Gamma(j/2)}
 =\frac{2Y_2(n,r)}{2^{r(f-1)/2}}.
\] Combining the density bounds,
\eqref{eq:local-gluing-two}, and $\alpha_2(L)\le2^n$ gives
\[
 X_t
 \ll 2^n\cdot2^{t(t+1)/2}\cdot2^{t(n-2t)/2}
         \cdot\frac{Y_2(n,r)}{2^{r(f-1)/2}}
 =2^{n+r}Y_2(n,r)\,2^{-(r-t)(f-t+1)/2}.
\]
Since $f\ge r$, the sum over $t$ is bounded by
\[
 \sum_{t=0}^r2^{-(r-t)(f-t+1)/2}
 =\sum_{j=0}^r2^{-j(f-r+j+1)/2}\le\sum_{j\ge0}2^{-j}=2.
\]
Each class counted by $b_n(a)$ occurs in a pair $(L,\sigma)$
with weight at least $1/|\Ogroup(L)|$. Summing the masses of these
pairs over $r$ and $t$ gives
\begin{equation}\label{eq:involution-sum-direct}
 \frac{b_n(a)}{\mathfrak m_n}
 \ll 2^n\sum_{r=a}^{n/2}2^rY_2(n,r).
\end{equation}

For $2\le r<n/2$, put $\delta=(n-2r-1)/2$.
For $x>\frac12$, log-convexity and the functional equation give
\[
 \Gamma(x)^2\le\Gamma(x-\tfrac12)\Gamma(x+\tfrac12)
 =\frac{\Gamma(x+\tfrac12)^2}{x-\tfrac12}.
\]
Iterating in half-steps and pairing the factors at opposite ends gives
\[
 \frac{\Gamma((n-r)/2)}{\Gamma((r+1)/2)}
 \ge 2^{-\delta}\left(\prod_{j=r}^{n-r-2}j\right)^{1/2}
 \ge 2^{-\delta}\bigl(r(n-r-2)\bigr)^{\delta/2}.
\]
It follows that
\[
 \frac{2Y_2(n,r+1)}{Y_2(n,r)}
 =\sqrt2(2\pi)^\delta
   \frac{\Gamma((r+1)/2)}{\Gamma((n-r)/2)}
 \le\sqrt2\left(\frac{4\pi}{\sqrt{r(n-r-2)}}\right)^\delta.
\]
Since $r(n-r-2)\ge n-2$ and $\delta\ge\frac12$, the ratio is
$O(n^{-1/4})$ uniformly in $r$. For sufficiently large $n$ it is at
most $1/2$, so the sum in \eqref{eq:involution-sum-direct} is bounded
by $2^{a+1}Y_2(n,a)$.
\end{proof}

\subsection{Gaussian Hermitian lattices of bounded determinant}
\begin{lemma}\label{lem:gaussian-bounded-determinant}
For integers $D,r\ge1$, let $\mathcal G_r(D)$ denote the set of
isometry classes of positive definite integral Hermitian
$\Z[\ii]$-lattices of rank $r$ and Hermitian determinant at most $D$.
Then
\begin{equation}\label{eq:gaussian-bounded-determinant}
 \sum_{[T]\in\mathcal G_r(D)}\frac1{|\Ugroup(T)|}
 \le \exp\{\tfrac12r^2\log r+C_Dr^2\}.
\end{equation}
The constant $C_D$ depends only on $D$.
Consequently, if $2r=n+O(1)$, division by $\mathfrak m_n$ gives
\begin{equation}\label{eq:gaussian-bounded-relative}
 \frac1{\mathfrak m_n}
 \sum_{[T]\in\mathcal G_r(D)}\frac1{|\Ugroup(T)|}
 \le\exp\{-\tfrac18n^2\log n+O_D(n^2)\}.
\end{equation}
\end{lemma}

\begin{proof}
Since $\Z[\ii]$ is principal, each lattice has an integral
Hermitian Gram matrix of determinant $d\in\{1,\ldots,D\}$.
Fix $d$. At primes not dividing $2d$ the lattice is unimodular,
and its local class is unique. Since $\prod_{j\ge2}\zeta(j)$
converges, the inverse-density product there satisfies
\[
 \prod_{j=1}^rL^{(2d)}(j,\chi_{-4}^{\,j})
 \le L^{(2d)}(1,\chi_{-4})\prod_{j\ge2}\zeta(j)=O_D(1).
\]
The fixed signature and the unique local classes away from $2d$
leave only the classes at the primes dividing $2d$ to determine the
genus. In the Hermitian mass formula \cite[Theorem~4.2.3]{Kirschmer},
the relative discriminant has norm $4$ and the dual index is $d^2$.
Summing over genera $\mathcal C$ of determinant $d$ and using
\eqref{eq:unitary-summed-density}, we obtain
\[
 \sum_{\mathcal C}\mathfrak m_{\mathcal C}^{\mathrm U}
 \ll_D \frac{d^r}{\pi^{r(r+1)/2}}\prod_{j=1}^r(j-1)!
       \prod_{p\mid2d}\left(\sum_{[H]}\beta_p(H)^{-1}\right)
 \ll_D \frac{d^r}{\pi^{r(r+1)/2}}\prod_{j=1}^r(j-1)!.
\]
Summing over $1\le d\le D$ gives
\begin{equation}\label{eq:gaussian-explicit-total-mass}
 \sum_{[T]\in\mathcal G_r(D)}\frac1{|\Ugroup(T)|}
 \le \frac{C_DD^r}{\pi^{r(r+1)/2}}\prod_{j=1}^r(j-1)!.
\end{equation}
Since
$\sum_{j=1}^r\log((j-1)!)=\tfrac12r^2\log r+O(r^2)$,
this proves \eqref{eq:gaussian-bounded-determinant}.
Equation~\eqref{eq:gaussian-bounded-relative} follows from
\eqref{eq:mass-log-growth}.
\end{proof}

\subsection{Estimates for the odd-prime factor}

\begin{lemma}\label{lem:prime-Y-estimates}
For each odd prime $p$ and $1\le r\le n/(p-1)$, put $d=r(p-1)$.
For fixed $D$, uniformly over $d<D$ as $n\to\infty$,
\begin{equation}\label{eq:fixed-Y}
 \log Y(n,r,p)=-\tfrac d2n\log n+O_D(n).
\end{equation}
Throughout the range $d\le n$,
\begin{equation}\label{eq:uniform-Y}
 \log Y(n,r,p)\le-\tfrac18dn\log n+3dn.
\end{equation}
\end{lemma}

\begin{proof}
For $d<D$, the parameters $p,r$ are bounded in terms of $D$.
Each of the $d/2$ factorials in the denominator of
\eqref{eq:prime-Y} has argument $n+O_D(1)$, so Stirling's formula
and the $O_D(n)$ logarithm of the numerator give \eqref{eq:fixed-Y}.

For $0\le x\le n$, use $x\log(x/n)\ge-n/e$ with $0\log0=0$.
Together with $\log(j!)\ge j\log j-j$, this gives
\begin{align*}
 \log\prod_{j=0}^{d/2-1}(n-d+2j)!
 &\ge\left(\frac{dn}{2}-\frac{d^2}{4}-\frac d2\right)\log n
       -\left(\frac12+\frac1{2e}\right)dn,\\
 \frac{p-1}{2}\sum_{j=1}^r\log((j-1)!)
 &\le\frac{d(r-1)}4\log n.
\end{align*}
The logarithm of the remaining numerator in \eqref{eq:prime-Y}
is at most $\tfrac{dn}{2}(\log(2\pi)+\tfrac12\log 3)$. Hence
\[
 \log Y(n,r,p)
 \le\left(-\frac{dn}{2}+\frac{d^2}{4}
                       +\frac{dr}{4}+\frac d4\right)\log n+2dn.
\]
Using $r\le d/2$, $d\le n$ and $\log n\le n$ gives \eqref{eq:uniform-Y}.
\end{proof}

\section{The first four coefficients}\label{app:explicit-coefficients}
For $1\le r\le4$, the coefficients in \eqref{eq:root-coefficients}
can be written in terms of ordinary representation averages as
\[
 a_r(n)=\sum_{T\in\mathscr R_r}c_T\mu_n(T).
\]
The constants $c_T$ are listed in Table~\ref{tab:root-coefficients}.

\begin{table}[htbp]
\centering
\caption{Constants $c_T$ for root lattices of ranks one through four}
\label{tab:root-coefficients}
\begin{tabular}{cll}
\toprule
$r$&$T\in\mathscr R_r$&$c_T$ in the same order\\
\midrule
$1$&$A_1$&$1$\\
$2$&$A_1^2,\ A_2$&$1/4,\ 1/3$\\
$3$&$A_1^3,\ A_1\oplus A_2,\ A_3$&$1/24,\ 1/6,\ 1/4$\\
$4$&$A_1^4,\ A_1^2\oplus A_2,\ A_2^2$&$1/192,\ 1/24,\ 1/36$\\
   &$A_1\oplus A_3,\ A_4,\ D_4$&$1/8,\ 1/5,\ 7/96$\\
\bottomrule
\end{tabular}
\end{table}

Solomon's 1963 proof of the Shephard--Todd identity \cite[p.~57, (1)]{Solomon1963} gives
\[
 \sum_{w\in W(T)}t^{\rank(w-I)}
       =\prod_{j=1}^r\bigl(1+(d_j-1)t\bigr),
 \qquad e(T)=\prod_{j=1}^r(d_j-1).
\]
Here $d_1,\ldots,d_r$ are the degrees of homogeneous algebraically
independent generators of the invariant polynomial algebra
$\R[T\otimes\R]^{W(T)}$. The numbers $d_i-1$ are the Weyl exponents. They are $1,2,\ldots,j$
for $A_j$ and $1,3,3,5$ for $D_4$. The product formula for $e(T)$ gives
\[
 e(A_j)=j!,\qquad e(D_4)=45,\qquad
 e(T_1\oplus T_2)=e(T_1)e(T_2).
\]
The isometry group orders used here are
\[
 |\Ogroup(A_j)|=2(j+1)!\quad(j\ge2),\qquad
 |\Ogroup(A_1^a)|=2^a a!,\qquad
 |\Ogroup(D_4)|=1152.
\]
In an orthogonal sum of irreducible root lattices, each type of
multiplicity $m$ contributes a factor $m!$ to the isometry group
order through permutations of its components.

A class in $D(A_1^a)$ with $j$ nonzero coordinates has value $j/4+\Z$.
The sets of values on the nonzero discriminant classes of
$A_2,A_3,A_4,D_4$ are, respectively,
\[
 \{1/3\},\quad\{3/8,1/2\},\quad\{2/5,3/5\},\quad\{1/2\}
 \pmod{\Z}.
\]
Taking sums for orthogonal products shows that among the root lattices
of rank at most four, only $D(A_1^4)$ has a nonzero isotropic class.
It is the sum of the four half-roots, and adjoining it gives $D_4$.

Consequently, the primitive closure of a nonprimitive copy of
$A_1^4$ is isometric to $D_4$, which contains exactly three
sublattices isometric to $A_1^4$. In the model with roots
$\pm e_i\pm e_j$, they
correspond to the three partitions of four coordinates into pairs.
Since $3|\Ogroup(A_1^4)|=|\Ogroup(D_4)|$, this gives
\[
 \emb_{\mathrm{pr}}(A_1^4,L)=\emb(A_1^4,L)-\emb(D_4,L).
\]
Thus $c_{D_4}=7/96$ in Table~\ref{tab:root-coefficients}.

For $n\ge24$, the binary coefficient formula
\cite[(8)]{Dickson2015}, expressed through Cohen's generalized class
numbers \cite{Cohen1975}, gives
\[
 \bigl(\mu_n(A_1^2),\mu_n(A_2)\bigr)
 =\frac{2}{\zeta(1-n/2)\zeta(3-n)}
      \bigl(L(2-n/2,\chi_{-4}),L(2-n/2,\chi_{-3})\bigr).
\]
The ternary formulas \cite[Lemma~5]{Lanphier2011}, based on
\cite[Theorems~1.1--1.2]{Katsurada1997}, give
\[
 \begin{aligned}
 \bigl(\mu_n(A_1^3),\mu_n(A_1\oplus A_2),\mu_n(A_3)\bigr)
 &=\frac{2n(n-2)}{|B_{n/2}B_{n-2}|}\\
 &\qquad{}\times\bigl(4^{n/2-2}-1,3^{n/2-2}-1,2^{n/2-2}-1\bigr).
 \end{aligned}
\]
Combining the rank-one formula in Theorem~\ref{thm:main} with
the binary and ternary representation averages and the weights in
Table~\ref{tab:root-coefficients} gives
\begin{equation}\label{eq:explicit-corrections}
 \begin{aligned}
 a_1(n)&=\frac{n}{|B_{n/2}|},\\
 a_2(n)&=\frac{3L(2-n/2,\chi_{-4})+4L(2-n/2,\chi_{-3})}
              {6\zeta(1-n/2)\zeta(3-n)},\\
 a_3(n)&=\frac{n(n-2)}{12|B_{n/2}B_{n-2}|}
      \bigl(4^{n/2-2}+4\cdot3^{n/2-2}+6\cdot2^{n/2-2}-11\bigr).
 \end{aligned}
\end{equation}

\section*{AI Use Disclosure}
We began with the idea of using contributions from low-rank root sublattices to identify the leading term of $h_n-2\mathfrak m_n$. This idea guided our interactive work with OpenAI Codex to develop and check the estimates needed for the proof, including bounds for sums of inverse local densities and estimates for passing from masses to class counts. We also used Codex for literature searches and for drafting and revising parts of the manuscript. We independently verified the final arguments and take full responsibility for the paper.

\section*{Acknowledgements}

S.Y. is supported by the Fundamental Research Funds for the
Central Universities (No.~20720260221).

\end{document}